\pdfoutput=1

\documentclass[11pt]{article}

\usepackage[margin=1.5cm]{geometry}
\usepackage{fullpage}
\usepackage{amsmath}
\usepackage{accents}
\usepackage{amsthm}
\usepackage{amssymb}
\usepackage[hidelinks]{hyperref}
\usepackage{cleveref}
\usepackage{textcomp}
\usepackage{enumerate}

\newcommand{\mbb}[1]{\mathbb{#1}}
\newcommand{\mbf}[1]{\mathbf{#1}}

\newcommand{\tr}{\textup{tr}}
\newcommand{\wt}{\widetilde}

\newcommand{\mc}{\mathcal}

\newcommand{\diag}{\textup{diag}}
\newcommand{\Tr}[1]{\left\langle#1\right\rangle}
\newcommand{\pf}{\textup{pf}}
\newcommand{\diff}{\,\mathrm{d}}
\renewcommand{\det}{\textup{det}}
\renewcommand{\Re}{\textup{Re}}
\renewcommand{\Im}{\textup{Im}}

\numberwithin{equation}{section}

\newtheorem{theorem}{Theorem}
\newtheorem{lemma}{Lemma}[section]
\newtheorem{proposition}{Proposition}[section]
\newtheorem{corollary}{Corollary}[section]

\numberwithin{theorem}{section}
\numberwithin{proposition}{section}
\numberwithin{corollary}{section}

\theoremstyle{remark}

\theoremstyle{definition}
\newtheorem{definition}{Definition}[section]

\title{The Distribution of Eigenvector Overlaps for Complex Eigenvalues of Real I.I.D. Matrices}
\author{Mohammed Osman\footnote{mohammed.osman@ista.ac.at}}
\date{Institute of Science and Technology Austria}

\begin{document}
\maketitle

\abstract{We compute the limiting distribution of the diagonal eigenvector overlaps corresponding to bulk complex eigenvalues of real random matrices with i.i.d. entries. Away from the real axis, the limit agrees with that found for the complex Ginibre ensemble. Near the real axis there is a different behaviour, which we express in terms of an integral over $\textup{U}(4)$.} 

\section{Introduction}

A characteristic property of non-Hermitian matrices is the non-orthogonality of eigenvectors. If $X$ is a non-Hermitian matrix, then we can write
\begin{align}
	X&=R\Lambda L^{*},
\end{align}
where $R$ and $L$ are the matrices of right and left eigenvectors respectively and $\Lambda$ is the diagonal matrix of eigenvalues. By writing $X$ in this way we have normalised the eigenvectors such that $L^{*}=R^{-1}$. The non-orthogonality is reflected in the so-called overlap matrix $\mc{O}$, with entries given by
\begin{align}
	\mc{O}_{n,m}&:=\mbf{r}_{n}^{*}\mbf{r}_{m}\mbf{l}_{m}^{*}\mbf{l}_{n}.
\end{align}
The matrix $\mc{O}$ controls the sensitivity of eigenvalues to perturbations. One manifestation of this occurs in the eigenvalue dynamics induced by a complex matrix Ornstein--Uhlenbeck process. If $X(t)$ satisfies 
\begin{align}
	\diff X(t)&=-\frac{1}{2}X(t)\diff t+\frac{1}{\sqrt{N}}\diff B(t),
\end{align}
where the entries of $B(t)$ are i.i.d. standard complex Brownian motions, then the eigenvalues satisfy (see e.g. \cite[Proposition A.1]{bourgade_distribution_2020})
\begin{align}
	\diff\lambda_{n}&=-\frac{1}{2}\lambda_{n}\diff t+\diff M_{n}(t),
\end{align}
where $\{M_{n}:n\in[N]\}$ is a family of martingales with quadratic variation
\begin{align}
	\diff\langle M_{n},\overline{M}_{m}\rangle_{t}&=\frac{1}{N}\mc{O}_{n,m}\diff t.
\end{align}
See \cite{grela_full_2018,bourgade_distribution_2020,esaki_eigenvalues_2026} for more details of these dynamics. In light of their relation to the sensitivity of eigenvalues, the overlaps are also called eigenvalue condition numbers in the numerical analysis literature (see e.g. \cite{banks_overlaps_2024}).

Chalker--Mehlig \cite{chalker_eigenvector_1998,chalker_statistical_2000} initiated the study of $\mc{O}$ for random $X$ by choosing $X$ according to the complex Ginibre ensemble (GinUE), in which the entries $X_{ij}$ are i.i.d. complex Gaussian entries with variance $N^{-1}$. They computed the expectation values
\begin{align}
	&\mbb{E}\sum_{n}\mc{O}_{n,n}\delta(\lambda_{n}-z)\label{eq:exp1},\\
	&\mbb{E}\sum_{n\neq m}\mc{O}_{n,n}\mc{O}_{m,m}\delta(\lambda_{n}-z)\delta(\lambda_{m}-w).
\end{align}
A rigourous computation of \eqref{eq:exp1} for any $|z|<1$ was later carried out by Walters--Starr \cite{walters_note_2015}. Bourgade--Dubach \cite{bourgade_distribution_2020} and Fyodorov \cite{fyodorov_statistics_2018} obtained the limiting distribution of the diagonal overlaps $\mc{O}_{n,n}$. Fyodorov was also able to obtain the distribution at the edge ($|z|=1$) and for real eigenvalues of the real Ginibre ensemble (GinOE). These works left open the corresponding result for complex eigenvalues of the GinOE, where only the expectation \eqref{eq:exp1} is known (due to Crumpton--Fyodorov--W\"{u}rfel \cite{wurfel_mean_2024}). The goal of this work is to fill this gap. In fact, we obtain the limiting distribution for general i.i.d. entries and not simply the GinOE. The class of matrices we consider is defined as follows.

\begin{definition}
We say that $X\in\mbb{R}^{N\times N}$ is a real i.i.d. matrix if the entries $X_{ij}$ are independent random variables satisfying
\begin{align}
	\mbb{E}X_{ij}&=0,\quad\mbb{E}X^{2}_{ij}=\frac{1}{N},\quad\mbb{E}|X_{ij}|^{p}\leq\frac{C_{p}}{N^{p/2}},\quad p\geq2.
\end{align}
\end{definition}

A real $N\times N$ matrix has $N_{\mbb{R}}$ real eigenvalues and $N_{\mbb{C}}$ complex conjugate pairs of eigenvalues. In the following, $\{\lambda_{n}:n\in[N_{\mbb{C}}]\}$ will always refer to eigenvalues in the upper half-plane. There are four limiting regimes to consider, according to whether or not the eigenvalue is near the real axis and the unit circle. We will call these regimes the real/complex bulk/edge, where eigenvalues in the real bulk/edge are near the real axis (in our chosen scaling, near means within a distance $O(N^{-1/2})$). In the complex bulk/edge, the limiting correlation functions of eigenvalues are the same as those of the GinUE \cite{forrester_eigenvalue_2007,sommers_general_2008,borodin_ginibre_2009}, and we expect the same to be true for the distribution of eigenvector overlaps. In the real bulk/edge, we expect a different behaviour. In this paper we will focus on the bulk because we borrow several computations from \cite{osman_bulk_2025}, but the method applies equally well to the edge.

Let
\begin{align}
	\rho_{c,z}(\lambda,s)&=\frac{1}{\pi s^{3}}e^{-s^{-1}}.
\end{align}
By \cite[Theorem 1.1]{bourgade_distribution_2020} and \cite[Theorem 2.3]{fyodorov_statistics_2018}, this is the limiting joint distribution of a bulk eigenvalue and overlap in the GinUE (after appropriately rescaling). Our first result shows that the distribution in the complex bulk for real i.i.d. matrices is also given by $\rho_{c,z}$. Throughout the paper we use $\mbb{C}_{+}$ to denote the upper half-plane and $\mbb{D}_{+}$ the upper half disk (excluding the real axis).
\begin{theorem}\label{thm1}
Let $X\in\mbb{M}_{N}(\mbb{R})$ be a real i.i.d. matrix. Fix $z\in\mbb{D}_{+}$ and $f\in C^{6}_{c}(\mbb{C}_{+}\times\mbb{R}_{+})$. Then there is an $\epsilon>0$ such that
\begin{align}
    \mbb{E}\left[\sum_{n=1}^{N_{\mbb{C}}}f\Bigl(N^{1/2}(\lambda_{n}-z),\frac{\mc{O}_{n,n}}{N(1-|\lambda_{n}|^{2})}\Bigr)\right]&=\int_{\mbb{C}_{+}}\int_{0}^{\infty}f(\lambda,s)\rho_{c,z}(\lambda,s)\diff s\diff \lambda+O(N^{-\epsilon}).
\end{align}
\end{theorem}
We remark that this distribution also arises in the spherical and truncated unitary ensembles of random matrices, as shown by Dubach \cite{dubach_eigenvector_2021}.

We also obtain an expression for the limiting distribution near the real axis, which is much more involved. To state it, let
\begin{align}
	S&:=\textup{diag}(1_{2},-1_{2}),\label{eq:S}\\
	\Delta&:=\textup{diag}(0,1,0,1,-1,0,-1,0).\label{eq:Delta}
\end{align}
For $A\in\mbb{C}^{4\times4},\,r\in\mbb{D},\,\delta\in\mbb{R}_{+},\,y\in\mbb{R}_{+},\,s\in\mbb{R}_{+}$, define the $8\times8$ matrices
\begin{align}
	M_{1}(A,r,\delta,y,s)&=\frac{\sqrt{\delta^{2}+4y^{2}}}{2ys(1-|r|^{2})} A\otimes\begin{pmatrix}-r&1\\1&-\bar{r}\end{pmatrix},\\
	M_{2}(A,r,\delta,y,s)&=2y\Delta\Bigl(A\otimes\begin{pmatrix}\delta&\sqrt{\delta^{2}+4y^{2}}\\\sqrt{\delta^{2}+4y^{2}}&\delta\end{pmatrix}\Bigr)\Delta,
\end{align}
and the function
\begin{align}
	P(A,r,\delta,y,s)&=\pf\Bigl(M_{1}(A,r,\delta,y,s)-M_{2}(A,r,\delta,y,s)\Bigr).
\end{align}
This is a polynomial of degree at most $4$ in $s^{-1}$.

Define the group integral
\begin{align}
	I(r,\delta,y,s)&=\int_{\textup{U}(4)/\textup{USp}(2)^{2}}e^{\frac{1}{2}y^{2}\tr(UJU^{T}S\bar{U}JU^{*}S)}P(UJU^{T},r,\delta,y,s)\diff U,\label{eq:I}
\end{align}
where $\diff U$ is the unnormalised Haar measure and
\begin{align}
	J&=\begin{pmatrix}0&1_{2}\\-1_{2}&0\end{pmatrix}.\label{eq:J}
\end{align}
Finally, let
\begin{align}
	\rho_{x,r}(\lambda,s)&=\frac{1}{(2\pi)^{6}s}\int_{0}^{\infty}\int_{\mbb{D}}\frac{2y\delta}{\sqrt{\delta^{2}+4y^{2}}(1-|r|^{2})^{3/2}}\nonumber\\
	&\times\exp\Bigl\{-\frac{1}{2}\delta^{2}-\frac{2y^{2}}{1-|r|^{2}}-\frac{\delta^{2}+4y^{2}+\delta\sqrt{\delta^{2}+4y^{2}}\Re(r)}{4y^{2}s(1-|r|^{2})}\Bigr\}I(r,\delta,y,s)\diff r\diff \delta,
\end{align}
where $y=\Im\lambda$. This is our expression for the joint density near the real axis.
\begin{theorem}\label{thm2}
Let $X$ be a real i.i.d. matrix. Fix $x\in(-1,1)$ and $f\in C^{6}_{c}(\mbb{C}_{+}\times\mbb{R}_{+})$. Then there is an $\epsilon>0$ such that
\begin{align}
	\mbb{E}\sum_{n=1}^{N_{\mbb{C}}}f\Bigl(N^{1/2}(\lambda_{n}-x),\frac{\mc{O}_{n,n}}{N(1-|\lambda_{n}|^{2})}\Bigr)&=\int_{\mbb{C}_{+}}\int_{0}^{\infty}f(\lambda,s)\rho_{x,r}(\lambda,s)\diff s \diff\lambda+O(N^{-\epsilon}).
\end{align}
\end{theorem}
Note that the lowest order term in $s^{-1}$ in $P(A,r,\delta,s)$ is $s^{-2}$, so the density has an inverse cubic tail $s^{-3}$ as in the complex bulk. This can be seen from the Pfaffian addition formula (see e.g. \cite[Lemma 4.2]{stembridge_nonintersecting_1990}),
\begin{align}
	\pf(A+B)&=\sum_{r=0}^{\lfloor n/2\rfloor}\sum_{|I|=2r}(-1)^{\sum_{i\in I}i-r}\pf(A_{I,I})\pf(B^{(I,I)}),
\end{align}
where $A_{I,J}$ ($B^{(I,J)}$) is the submatrix indexed by rows in $I$ ($I^{c}$) and columns in $J$ ($J^{c}$). Since $\Delta$ has four rows identically equal to zero, if $B=M_{2}$ then $\pf B^{(I,I)}=0$ if $|I|<4$.

\subsection{Proof Outline}
The starting point of the proof is the partial Schur decomposition
\begin{align}
	X&=U\begin{pmatrix}Z&W^{T}\\0&Y\end{pmatrix}U^{T},\label{eq:partial}
\end{align}
where 
\begin{align}
	Z&=\begin{pmatrix}x&b\\-c&x\end{pmatrix}
\end{align}
has eigenvalues $\lambda$ and $\bar{\lambda}$, with $\lambda=x+iy$ and $y=\sqrt{bc}$. As observed by Fyodorov \cite{fyodorov_statistics_2018}, the overlap is invariant under orthogonal transformations of the left and right eigenvectors, so one can compute instead the overlap $\mc{O}_{\lambda}$ of the partially upper triangular matrix $U^{T}XU$. Thus we need to compute
\begin{align}
	\int f\bigl(\lambda,\mc{O}_{\lambda}(Z,W,Y)\bigr)e^{-\frac{N}{2}\tr(|Z|^{2}+|W|^{2}+|Y|^{2})}|\det(Y-z)|^{2}\diff Y\diff W\diff Z,\label{eq:outline1}
\end{align}
where the Gaussian factors come from the Gaussian density of $X$ and the factor $|\det(Y-z)|^{2}$ comes from the Jacobian of \eqref{eq:partial}.

The key step is to make a change of variable so that the overlap no longer depends on $Y$. To do this we define $V\in\mbb{R}^{(N-2)\times2}$ by
\begin{align}
	W=Y^{T}V-VZ^{T}.
\end{align}
Let $R,\,L\in\mbb{C}^{2\times2}$ denote the matrices of right and left eigenvectors of $Z$ respectively. Then the corresponding matrices of right and left eigenvectors of $U^{T}XU$ are
\begin{align}
	\begin{pmatrix}R\\0\end{pmatrix},\,\begin{pmatrix}L\\-VL\end{pmatrix},
\end{align}
and the associated $2\times 2$ matrix of overlaps is
\begin{align}
	\begin{pmatrix}\mc{O}_{\lambda,\lambda}&\mc{O}_{\lambda,\bar{\lambda}}\\\mc{O}_{\bar{\lambda},\lambda}&\mc{O}_{\bar{\lambda},\bar{\lambda}}\end{pmatrix}=R^{*}R\odot(L^{*}(1+V^{T}V)L)^{T},\label{eq:outline2}
\end{align}
where $\odot$ denotes the entrywise product. Since the overlap does not depend on $Y$, \eqref{eq:outline1} becomes
\begin{align}
	\int f\bigl(\lambda,\mc{O}_{\lambda}(Z,V)\bigr)e^{-\frac{N}{2}\tr|Z|^{2}}F(Z,V)\diff V\diff Z,\label{eq:outline3}
\end{align}
where
\begin{align}
	F(Z,V)&=\int e^{-\frac{N}{2}\tr(|Y^{T}V-VZ^{T}|^{2}+|Y|^{2})}|\det(Y-z)|^{4}\diff Y.
\end{align}
The extra factor of $|\det(Y-z)|^{2}$ comes from the Jacobian of the map $W\mapsto V$. We can evaluate $F$ explicitly by the supersymmetry method to obtain 
\begin{align}
	F(Z,V)&=\frac{\exp\Bigl\{-\frac{N}{2}\tr(1+V^{T}V)^{-1}ZV^{T}VZ^{T}\Bigr\}}{\det^{(N-2)/2}(1+V^{T}V)}\times\textup{ rational in $\sqrt{V^{T}V}$},
\end{align}
where the rational term is not relevant for the large $N$ behaviour. Since the integrand is a function of $V^{T}V$ alone, we make a polar decomposition $V=UP^{1/2}$ with $P\in\textup{Pos}_{2}(\mbb{R})$ and integrate over $U$. After this, \eqref{eq:outline3} becomes
\begin{align}
	\int f\bigl(\lambda,\mc{O}_{\lambda}(Z,P)\bigr)e^{-N\tr|Z|^{2}}\wt{F}(Z,P)\diff P\diff Z,
\end{align}
where
\begin{align}
	\wt{F}(Z,P)&=\frac{\det^{(N-5)/2}(P)\exp\Bigl\{-\frac{N}{2}\tr(1+P)^{-1}ZPZ^{T}\Bigr\}}{\det^{(N-2)/2}(1+P)}\times\textup{ rational in $P$},
\end{align}
and the factor $\det^{(N-5)/2}(P)$ comes from the Jacobian of $V=UP^{1/2}$. This form suggests that we should apply Laplace's method, with the asymptotic behaviour determined by
\begin{align}
	\phi(P)&=-\tr\log\Bigl(1-\frac{1}{1+P}\Bigr)-\tr\Bigl(ZZ^{T}\frac{1}{1+P}\Bigr)+\tr\Bigl(\frac{1}{1+P}Z(1+P)Z^{T}\Bigr).
\end{align}
Using $-\log(1-x)\geq x$, we have
\begin{align}
	\phi(P)&\geq\tr\Bigl((1-ZZ^{T})\frac{1}{1+P}\Bigr)+\tr\Bigl(\frac{1}{1+P}Z(1+P)Z^{T}\Bigr).
\end{align}
In the bulk, $1-ZZ^{T}\geq c>0$ and the first term serves to localise the integral to the region $P\geq N/\log^{2}N$, whereas the second term determines the relative sizes of the diagonal and off-diagonal entries of $P$. It is this term which distinguishes the real and complex bulk. To see why, it is convenient to introduce variables $(a,r)\in\mbb{R}_{+}\times\mbb{C}$ by
\begin{align}
	L^{*}(1+P)L&=a\begin{pmatrix}1&\bar{r}\\r&1\end{pmatrix}
\end{align}
(recall that $L\in\mbb{C}^{2\times2}$ is the matrix of left eigenvectors of $Z$). In these variables, we have
\begin{align}
	\tr\Bigl(\frac{1}{1+P}Z(1+P)Z^{T}\Bigr)&=2|\lambda|^{2}+\frac{4y^{2}|r|^{2}}{1-|r|^{2}}.
\end{align}
From this we see that in the complex bulk (when $y>c>0$), $|r|$ is suppressed and $L^{*}(1+P)L$ is approximately diagonal. In view of \eqref{eq:outline2}, the matrix of overlaps is also approximately diagonal. In other words,
\begin{align}
	\frac{\mc{O}_{\lambda,\bar{\lambda}}}{\sqrt{\mc{O}_{\lambda,\lambda}\mc{O}_{\bar{\lambda},\bar{\lambda}}}}&=o(1).
\end{align}
This agrees with the expectation that the overlaps between distant eigenvalues should be approximately independent.

In the real bulk, $r$ and hence $\mc{O}_{\lambda,\bar{\lambda}}$ are not negligible, and we cannot approximate the $r$-integral by a Gaussian integral. Thus we have to retain the term
\begin{align}
	\exp\Bigl\{-\frac{2Ny^{2}|r|^{2}}{1-|r|^{2}}\Bigr\}
\end{align}
in the integrand, which complicates our expression for the final result.

To extend these results to general i.i.d. matrices, we follow the arguments in \cite{osman_universality_2026}. This entails repeating the above calculations for Gaussian-divisible matrices $X+\sqrt{t}Y$, where $X$ is an i.i.d. matrix, $Y$ is an independent GinOE matrix and $t=N^{-\epsilon}$ for some $\epsilon>0$. Once we have universality of Gaussian-divisible matrices, universality for general matrices follows by Girko's formula and the Lindeberg method, using the approximate overlap
\begin{align}
	\Bigl(\int_{0}^{N^{\xi}\eta}\tr\Im\bigl(G_{\lambda}(E+i\eta)\bigr)F\Im\bigl(G_{\lambda}(E+i\eta)\bigr)F^{*}\diff E\Bigr)^{\!-1},
\end{align}
where
\begin{align}
	G_{\lambda}(w)&=\begin{pmatrix}-w&X-\lambda\\X^{T}-\bar{\lambda}&-w\end{pmatrix}^{-1},\quad F=\begin{pmatrix}0&1_{N}\\0&0\end{pmatrix},
\end{align}
and $\eta=N^{-1-\epsilon}$.

The rest of this paper is organised as follows. In Section \ref{sec:GinOE}, we prove Theorems \ref{thm1} and \ref{thm2} for the GinOE. In Section \ref{sec:gaussiandivisible}, we prove that the distribution is universal for Gaussian-divisible matrices. In Section \ref{sec:thmproof} we sketch the proofs of Theorems \ref{thm1} and \ref{thm2}, which follow \cite{osman_universality_2026}. In the appendix we collect some deferred proofs.

\paragraph{Notation} We write $X\sim\mu$ when $X$ is a random variable distributed according to $\mu$. We denote arbitrary positive constants by $C$ and $c$. We write $X\prec Y$ or $X=O_{\prec}(Y)$ if for any $\xi,\,D>0$ we have
\begin{align}
	\mbb{P}\bigl(|X|>N^{\xi}|Y|\bigr)\leq N^{-D}.
\end{align}
We denote by $\textup{O}(n,m)$ the Stiefel manifold of partial isometries $U\in\mbb{R}^{n\times m}$; by $\mbb{M}_{n}(\mbb{F})$ the set of $n\times n$ matrices with $\mbb{F}$-valued entries; by $\textup{Skew}_{n}(\mbb{F})$ the set of $n\times n$ skew-symmetric matrices; by $\textup{Pos}_{n}(\mbb{F})$ the set of $n\times n$ positive matrices. For $A\in\mbb{M}_{n}(\mbb{F})$, we write $\Tr{A}=n^{-1}\tr A$ and $|A|=\sqrt{AA^{*}}$.

\paragraph{Acknowledgements} This work was supported by ERC Advanced Grant ``RMTBeyond" No. 101020331. Part of this work was carried out while the author was at Queen Mary University of London, supported by RF/ERE/210051.

\paragraph{AI Statement} AI was not used in this work.

\section{Proof of Theorems \ref{thm1} and \ref{thm2} for the GinOE}\label{sec:GinOE}
Let $X\in\mbb{M}_{N}(\mbb{R})$ have a complex eigenvalue $\lambda=x+iy\in\mbb{C}_{+}$. Let $y=\sqrt{bc}$, where $b>c$, and define
\begin{align}
    Z&=\begin{pmatrix}x&b\\-c&x\end{pmatrix}.\label{eq:Z}
\end{align}
There are matrices $U\in \textup{O}(N)$, $W\in\mbb{R}^{(N-2)\times2}$ and $Y\in\mbb{M}_{N-2}(\mbb{R})$ such that
\begin{align}
    X&=U\begin{pmatrix}Z&W^{T}\\0&Y\end{pmatrix}U^{T}.\label{eq:partialSchur}
\end{align}
If $X\sim GinOE(N)$, then we have the following formula for expectation values of linear statistics.
\begin{lemma}[Theorem 5.2 in \cite{edelman_probability_1997}]\label{lem:partialSchur}
Let $f:\mbb{R}^{2\times2}\times\mbb{R}^{(N-2)\times2}\times\mbb{R}^{(N-2)\times(N-2)}\to\mbb{C}$ be measurable. Then
\begin{align}
	\mbb{E}\sum_{n=1}^{N_{\mbb{C}}}f(Z_{n},W_{n},Y_{n})&=c_{N}\int_{\mbb{C}_{+}}\int_{0}^{\infty}\int_{\mbb{R}^{(N-2)\times2}}\int_{\mbb{M}_{N-2}(\mbb{R})}e^{-N|\lambda|^{2}-\frac{N}{2}\tr(|W|^{2}+|Y|^{2})}\nonumber\\
	&\times|\det(Y-z)|^{2}f(Z,W,Y)\diff Y\diff W\diff\rho_{y}(\delta)\diff \lambda,\label{eq:partialSchur2}
\end{align}
whenever the integral exists, where
\begin{align}
	\diff\rho_{y}(\delta)&=\frac{2y\delta}{\sqrt{\delta^{2}+4y^{2}}}e^{-\frac{N}{2}\delta^{2}}\diff\delta\label{eq:rho_y}
\end{align}
and
\begin{align}
	c_{N}&=\Bigl(\frac{N}{2\pi}\Bigr)^{\!N^{2}/2}\textup{Vol}(\textup{O}(N,2)).
\end{align}
\end{lemma}

For reference we record the matrices of right and left eigenvectors of $Z$:
\begin{align}
	R&=\frac{1}{\sqrt{2y}}\begin{pmatrix}\sqrt{b}&\sqrt{b}\\i\sqrt{c}&-i\sqrt{c}\end{pmatrix},\label{eq:R}\\
	L&=\frac{1}{\sqrt{2y}}\begin{pmatrix}\sqrt{c}&\sqrt{c}\\i\sqrt{b}&-i\sqrt{b}\end{pmatrix}.\label{eq:L}
\end{align}
Note that $RL^{*}=LR^{*}=1_{2}$. We also define
\begin{align}
	\Lambda&=\begin{pmatrix}\lambda&0\\0&\bar{\lambda}\end{pmatrix},\label{eq:Lambda}
\end{align}
so that $Z=R\Lambda L^{*}$.

In the following lemma we record our earlier observation about the expression for the eigenvector overlap in terms of $Z,W$ and $Y$.
\begin{lemma}
Let $V\in\mbb{R}^{(N-2)\times2}$ be such that
\begin{align}
    W&=Y^{T}V-VZ^{T};\label{eq:VtoW}
\end{align}
then
\begin{align}
    \mc{O}_{2}&:=\begin{pmatrix}\mc{O}_{\lambda,\lambda}&\mc{O}_{\lambda,\bar{\lambda}}\\\mc{O}_{\bar{\lambda},\lambda}&\mc{O}_{\bar{\lambda},\bar{\lambda}}\end{pmatrix}=R^{*}R\odot\bigl(L^{*}(1+V^{T}V)L\Bigr)^{\!T}.\label{eq:overlapFormula}
\end{align}
\end{lemma}

Our goal is to evaluate
\begin{align}
	\mc{L}(f)&:=\mbb{E}\Bigl[\sum_{n=1}^{N_{\mbb{C}}}f(\lambda_{n},\mc{O}_{\lambda_{n},\lambda_{n}})\Bigr].
\end{align}
Making the change of variables $W\mapsto V$ in \eqref{eq:partialSchur2}, we have
\begin{align}
	\mc{L}(f)&=c_{N}\int_{\mbb{C}_{+}}\int_{0}^{\infty}\int_{\mbb{R}^{(N-2)\times2}}f(\lambda,\mc{O}_{\lambda,\lambda})F(\lambda,\delta,V)\diff V\diff\rho_{y}(\delta)\diff \lambda,
\end{align}
where
\begin{align}
	F(\lambda,\delta,V)&=e^{-N|\lambda|^{2}}\int_{\mbb{M}_{N-2}(\mbb{R})}e^{-\frac{N}{2}\tr\bigl(|Y^{T}V-VZ^{T}|^{2}+|Y|^{2}\bigr)}|\det(Y-\lambda)|^{4}\diff Y.
\end{align}

In the following lemma we obtain a formula for $F$ in terms of the positive $2\times2$ matrix $P=V^{T}V$. To state it in a compact form we define 
\begin{align}
	\eta_{\lambda}&=\sqrt{1-|\lambda|^{2}},\label{eq:eta1}
\end{align}
and the functions
\begin{align}
    \phi(\lambda,\delta,P)&=\tr(1+P)^{-1}ZPZ^{T}-\log\det\frac{P}{1+P}-2|\lambda|^{2},\label{eq:phi}
\end{align}
and
\begin{align}
    \psi(\lambda,\delta,P)&=\frac{\det^{3/2}P}{\det^{3}(1+P)}\int_{\textup{Skew}_{4}(\mbb{C})}h(Q,P)\pf^{N-4}\begin{pmatrix}Q&\Lambda_{4}\\-\Lambda_{4}&Q^{*}\end{pmatrix}e^{-\frac{N}{2}\tr(|Q|^{2}-\eta_{\lambda}^{2})}\diff Q,\label{eq:psi}
\end{align}
and the function
\begin{align}
    h(\lambda,\delta,Q,P)&=\pf\begin{pmatrix}Q\otimes P^{-1}&\Lambda_{4}\otimes(1+P^{-1})-1_{4}\otimes Z^{T}\\-\Lambda_{4}\otimes(1+P^{-1})+1_{4}\otimes Z&Q^{*}\otimes(1+P^{-1})\end{pmatrix},\label{eq:h}
\end{align}
on $\textup{Skew}_{4}(\mbb{C})\times\mathrm{Pos}_{2}(\mbb{R})$. Here we have defined the diagonal matrix
\begin{align}
	\Lambda_{4}&=\begin{pmatrix}\lambda1_{2}&0\\0&\bar{\lambda}1_{2}\end{pmatrix}.\label{eq:Z4}
\end{align}
\begin{lemma}\label{lem:Fformula}
Let $V=UP^{1/2}$, where $U\in\textup{O}(N-2,2)$ and $P\in\textup{Pos}_{2}(\mbb{R})$. Then
\begin{align}
    F(\lambda,\delta,V)&=2^{6}\Bigl(\frac{2\pi}{N}\Bigr)^{\!(N-2)^{2}/2-6}\det^{-(N-5)/2}(P)\psi(\lambda,\delta,P)e^{-\frac{N}{2}\phi(\lambda,\delta,P)}.\label{eq:expectation}
\end{align}
\end{lemma}
The proof is by the supersymmetry method and deferred to the appendix. As a byproduct, we obtain an exact formula for the overlap distribution in terms of an integral over $2\times2$ positive matrices.
\begin{corollary}
We have
\begin{align}
	\mc{L}(f)&=c'_{N}\int_{\mbb{C}_{+}}\int_{0}^{\infty}\int_{\textup{Pos}_{2}(\mbb{R})}f(\lambda,O_{\lambda,\lambda})\psi(\lambda,\delta,P)e^{-\frac{N}{2}\phi(\lambda,\delta,P)}\diff P\diff\rho_{y}(\delta)\diff\lambda,
\end{align}
where
\begin{align}
	c'_{N}&=2^{4}\Bigl(\frac{N}{2\pi}\Bigr)^{\!2N+4}e^{-2N}\textup{Vol}(\textup{O}(N,2))\textup{Vol}(\textup{O}(N-2,2))\\
	&=\Bigl[1+O\Bigl(\frac{1}{N}\Bigr)\Bigr]2^{6}\Bigl(\frac{N}{2\pi}\Bigr)^{\!9}.\label{eq:c'}
\end{align}
\end{corollary}
\begin{proof}
The Jacobain of $V=UP^{1/2}$ is \[\diff V=\frac{1}{4}\det^{(N-5)/2}(P)\diff P\diff U,\] which cancels the determinant in \eqref{eq:expectation}.
\end{proof}

We introduce the variables $(a,r)\in\mbb{R}_{+}\times\mbb{C}$ by
\begin{align}
	L^{*}(1+P)L&=a\begin{pmatrix}1&\bar{r}\\r&1\end{pmatrix}.\label{eq:ar}
\end{align}
Explicitly, we have
\begin{align}
	a&=\frac{c(1+p_{1})+b(1+p_{2})}{2y},\label{eq:a}\\
	r&=\frac{c(1+p_{1})-b(1+p_{2})+2iyp}{2ay}.\label{eq:r}
\end{align}
Since $P>0$, the domain of $(a,r)$ is not the full space $\mbb{R}_{+}\times\mbb{C}$ but the subset
\begin{align}
	\Omega&:=\Bigl\{(a,r):a>\frac{b+c}{2y},\,\Bigl(a-\frac{b+c}{2y}\Bigr)^{\!2}-\Bigl|r+\frac{\delta}{2y}\Bigr|^{2}>0\Bigr\}.\label{eq:Omega}
\end{align}
The Jacobian of the map $(p_{1},p_{2},p)\mapsto(a,r)$ is $2a^{2}$. In terms of $a$ and $r$, the matrix of overlaps is given by
\begin{align}
	\mathcal{O}_{2}&=\frac{a}{2y}\begin{pmatrix}\sqrt{\delta^{2}+4y^{2}}&\delta r\\\delta\bar{r}&\sqrt{\delta^{2}+4y^{2}}\end{pmatrix}.
\end{align}
We split the remaining analysis into two subsections, one for the complex bulk and the other for the real bulk.

\subsection{Complex Bulk}
We recall that in the complex bulk we have $\lambda=x+iy$ with $y>c>0$ for some fixed constant $c$. First we restrict the integral to large $P$ (we identify $\Omega$ with $\textup{Pos}_{2}(\mbb{R})$ under the map \eqref{eq:ar}).
\begin{lemma}\label{lem:Papproxc}
Let $\lambda\in\mbb{D}_{+}$, $y>c>0,\,\delta<N^{-1/2}\log N$ and 
\begin{align}
	\Omega_{c}&:=\Bigl\{(a,r)\in\mbb{R}_{+}\times\mbb{C}:a>\frac{N}{\log^{2}N},\,|r|<\frac{\log N}{\sqrt{N}}\Bigr\}.\label{eq:Omegac}
\end{align}
Then
\begin{align}
	\int_{\textup{Pos}_{2}(\mbb{R})\setminus\Omega_{c}}\psi(\lambda,\delta,P)e^{-\frac{N}{2}\phi(\lambda,\delta,P)}\diff P&\leq e^{-c\log^{2}N}.
\end{align}
\end{lemma}
\begin{proof}
Using the inequality $-\tr\log(1-X)\geq \tr X$, we find
\begin{align}
	\phi(\lambda,\delta,P)&\geq\tr\bigl((1-ZZ^{T})(1+P)^{-1}\bigr)+\tr(1+P)^{-1}Z(1+P)Z^{T}-2|\lambda|^{2}.\label{eq:phi1}
\end{align}
If $\lambda\in\mbb{D}_{+}$ and $\delta<N^{-1/2}\log N$, then
\begin{align}
	ZZ^{T}\leq\frac{(\sqrt{4|\lambda|^{2}+\delta^{2}}+\delta)^{2}}{4}\leq1-\epsilon,\label{eq:bulk}
\end{align}
for some $\epsilon\in(0,1)$. Thus both terms in the right-hand side of \eqref{eq:phi1} are positive. The second term is given by
\begin{align*}
	\tr(1+P)^{-1}Z(1+P)Z^{T}-2|\lambda|^{2}&=\frac{4y^{2}|r|^{2}}{1-|r|^{2}},
\end{align*}
which, in view of the assumption $y>c>0$, leads to the restriction $|r|<\frac{\log N}{\sqrt{N}}$. Using \eqref{eq:bulk}, the first term is bounded below by
\begin{align*}
	\tr\bigl((1-ZZ^{T})(1+P)^{-1}\bigr)&=\epsilon\tr(1+P)^{-1}.
\end{align*}
Thus we can restrict to $P>\frac{N}{\log^{2}N}$. In this region, $p_{i}>\frac{N}{\log^{2}N}$ and so by \eqref{eq:a} we have $a>\frac{N}{\log^{2}N}$.
\end{proof}

Now we consider the integral over $Q$.
\begin{lemma}
Let $\lambda\in\mbb{D}_{+}$, $y>c>0$ and
\begin{align}
    \Gamma_{c}&:=\left\{\begin{pmatrix}Q_{11}&Q_{12}\\-Q_{12}^{T}&Q_{22}\end{pmatrix}:\|Q_{jj}\|<\frac{\log N}{\sqrt{N}},\,\||Q_{12}|^{2}-\eta_{\lambda}^{2}\|<\frac{\log N}{\sqrt{N}}\right\}.\label{eq:Gammac}
\end{align}
Then
\begin{align}
    \left|\int_{\mbb{M}_{4}^{skew}(\mbb{C})\setminus\Gamma_{c}}h(\lambda,\delta,Q,P)\pf^{N-4}\begin{pmatrix}Q&\Lambda_{4}\\-\Lambda_{4}&Q^{*}\end{pmatrix}e^{-\frac{N}{2}\tr(|Q|^{2}-\eta_{\lambda}^{2})}\diff Q\right|&\leq e^{-c\log^{2}N}.
\end{align}
\end{lemma}
\begin{proof}
This is essentially contained in \cite{osman_bulk_2025} so we only give a sketch of the proof, which is based on Laplace's method and Fisher's inequality. First observe that $h(\lambda,\delta,Q,P)$ is a polynomial in $Q$ with degree 8, so is irrelevant for large $N$ asymptotics. Let
\begin{align*}
	D&:=\pf\begin{pmatrix}Q&\Lambda_{4}\\-\Lambda_{4}&Q^{*}\end{pmatrix}.
\end{align*}
Since $|\pf A|=|\det^{1/2}A|$, we have
\begin{align*}
	D&\leq\det^{1/4}\begin{pmatrix}QQ^{*}+|\Lambda_{4}|^{2}&\Lambda_{4}Q-Q\Lambda_{4}^{*}\\Q^{*}\Lambda_{4}^{*}-\Lambda_{4}Q^{*}&Q^{*}Q+|\Lambda_{4}|^{2}\end{pmatrix}.
\end{align*}
Recall Fisher's inequality: if $A=(A_{ij})>0$, then
\begin{align*}
	\det A&\leq\prod_{i}\det A_{ii}.
\end{align*}
Using this on $D$, we have
\begin{align*}
	D&\leq\prod_{i=1}^{4}\bigl((QQ^{*})_{ii}+|\lambda|^{2}\bigr)\det^{1/4}\bigl((Q^{*}Q)_{ii}+|\lambda|^{2}\bigr),
\end{align*}
and hence
\begin{align*}
	e^{-\frac{N}{2}\tr(QQ^{*})}D^{N}&\leq\exp\Bigl\{-\frac{N}{4}\sum_{i}\Bigl(f((QQ^{*})_{ii})+f((Q^{*}Q)_{ii})\Bigr),
\end{align*}
where
\begin{align*}
	f(x)&=x-\log(x+|z|^{2}).
\end{align*}
This allows us to restrict to the region
\begin{align}
	\Gamma_{1}&:=\Bigl\{Q:|(QQ^{*})_{ii}-\eta^{2}_{\lambda}|<\frac{\log N}{\sqrt{N}}\Bigr\}.
\end{align}
Using Fisher's inequality again with the principal submatrix indexed by $\{i,j\}$ for $i,j\in[4]$, we have
\begin{align*}
	D&\leq\prod_{k=1}^{4}\bigl((QQ^{*})_{kk}+|\lambda|^{2}\bigr)\det^{1/4}\bigl((Q^{*}Q)_{kk}+|\lambda|^{2}\bigr)\\
	&\times\Bigl(1-\frac{|(QQ^{*})_{ij}|^{2}}{((QQ^{*})_{ii}+|\lambda|^{2})((QQ^{*})_{jj}+|\lambda|^{2})}\Bigr)^{\!1/4}.
\end{align*}
which allows us to restrict to the region
\begin{align}
	\Gamma_{2}&:=\Gamma_{1}\cap\Bigl\{Q:|(QQ^{*})_{ij}|<\frac{\log N}{\sqrt{N}},\,i,j\in[4]\Bigr\}.
\end{align}
Finally, using Fisher's inequality again but selecting the principal submatrix indexed by $\{i,j+2\}$ for $i,j\in[2]$, we have
\begin{align*}
	D&\leq\prod_{k=1}^{4}\bigl((QQ^{*})_{kk}+|\lambda|^{2}\bigr)\det^{1/4}\bigl((Q^{*}Q)_{kk}+|\lambda|^{2}\bigr)\\
	&\times\Bigl(1-\frac{4y^{2}|Q_{ij}|^{2}}{((QQ^{*})_{ii}+|\lambda|^{2})((Q^{*}Q)_{jj}+|\lambda|^{2})}\Bigr)^{\!1/4}.
\end{align*}
With a similar bound for $i,j\in\{3,4\}$, we can restrict to the region
\begin{align}
	\Gamma_{3}&:=\Gamma_{1}\cap\Gamma_{2}\cap\Bigl\{Q:|Q_{ij}|<\frac{\log N}{\sqrt{N}y},\,|Q_{2+i,2+j}|<\frac{\log N}{\sqrt{N}y}\,i,\,j\in[2]\Bigr\}.
\end{align}
In $\Gamma_{3}$, we have
\begin{align*}
	(QQ^{*})_{i,j+2}&=\eta^{2}_{\lambda}\delta_{ij}+O\Bigl(\frac{\log N}{\sqrt{N}}\Bigr),\qquad i,j\in[2],\\
	(QQ^{*})_{i+2,j}&=\eta^{2}_{\lambda}\delta_{ij}+O\Bigl(\frac{\log N}{\sqrt{N}}\Bigr),\qquad i,j\in[2],
\end{align*}
and
\begin{align*}
	(QQ^{*})_{ij},\,(QQ^{*})_{i+2,j+2}&=O\Bigl(\frac{\log N}{\sqrt{N}}\Bigr),\qquad i,j\in[2],
\end{align*}
where the last bound uses the fact that $y>c>0$. Thus $\Gamma_{3}\subset\Gamma_{c}$.
\end{proof}

In $\Omega_{c}$, we can approximate $h(\lambda,\delta,P,Q)$ as follows.
\begin{lemma}\label{lem:happroxc}
Let $\lambda\in\mbb{D}_{+}$, $y>c>0,\,\delta<N^{-1/2}\log N,\,P\in\Omega_{c}$ and $Q\in\Gamma_{c}$. Then
\begin{align}
	h(\lambda,\delta,P,Q)&=\Bigl[1+O\Bigl(\frac{\log N}{\sqrt{N}}\Bigr)\Bigr]\frac{(2y\eta_{\lambda})^{4}}{a^{2}}.\label{eq:happroxc}
\end{align}
\end{lemma}
\begin{proof}
Let
\begin{align*}
	A&:=\begin{pmatrix}Q&\Lambda_{4}\\-\Lambda_{4}&Q^{*}\end{pmatrix}\otimes P^{-1},\\
	B&:=\begin{pmatrix}0&\Lambda_{4}\otimes1_{2}-1_{4}\otimes Z^{T}\\-\Lambda_{4}\otimes1_{2}+1_{4}\otimes Z&Q^{*}\otimes 1_{2}\end{pmatrix},
\end{align*}
so that
\begin{align}
	h(\lambda,\delta,P,Q)&=\pf(A+B).
\end{align}
Writing $Z=R\Lambda R^{-1}$, we have
\begin{align*}
	B&=\begin{pmatrix}1_{4}\otimes R^{-T}&0\\0&1_{4}\otimes R\end{pmatrix}B'\begin{pmatrix}1_{4}\otimes R^{-1}&0\\0&1_{4}\otimes R^{T}\end{pmatrix},
\end{align*}
where
\begin{align*}
	B'&=\begin{pmatrix}0&\Lambda_{4}\otimes1_{2}-1_{4}\otimes \Lambda\\-\Lambda_{4}\otimes 1_{2}+1_{4}\otimes \Lambda&Q^{*}\otimes (R^{T}R)^{-1}\end{pmatrix}.
\end{align*}
Using $\pf(XYX^{T})=\det(X)\pf(Y)$, we have
\begin{align}
	h(\lambda,\delta,P,Q)&=\pf(A'+B'),
\end{align}
where
\begin{align*}
	A'&=\begin{pmatrix}Q\otimes R^{T}P^{-1}R&\Lambda_{4}\otimes R^{T}P^{-1}R^{-T}\\-\Lambda_{4}\otimes R^{-1}P^{-1}R&Q^{*}\otimes R^{-1}P^{-1}R^{-T}\end{pmatrix}.
\end{align*}
Recall that
\begin{align}
	(1+P)^{-1}&=\frac{1}{ay(1-|r|^{2})}\begin{pmatrix}c(1-\Re r)&-y\Im r\\-y\Im r&b(1+\Re r)\end{pmatrix}.
\end{align}
When $\delta<N^{-1/2}\log N$ and $P\in \Omega_{c}$, we have
\begin{align*}
	b,c&=\Bigl[1+O\Bigl(\frac{\log N}{\sqrt{N}}\Bigr)\Bigr]y,\\
	|r|&=O\Bigl(\frac{\log N}{\sqrt{N}}\Bigr),
\end{align*}
and hence
\begin{align*}
	P^{-1}&=\Bigl[1+O\Bigl(\frac{\log^{2}N}{N}\Bigr)\Bigr](1+P)^{-1}\\
	&=\Bigl[1+O\Bigl(\frac{\log N}{\sqrt{N}}\Bigr)\Bigr]\frac{1}{a}.
\end{align*}
We also have
\begin{align*}
	R^{T}R&=\frac{1}{2y}\begin{pmatrix}\delta&\sqrt{\delta^{2}+4y^{2}}\\\sqrt{\delta^{2}+4y^{2}}&\delta\end{pmatrix}\\
	&=E+O\Bigl(\frac{\log N}{\sqrt{N}}\Bigr),
\end{align*}
where
\begin{align*}
	E&=\begin{pmatrix}0&1\\1&0\end{pmatrix}.
\end{align*}
Inserting these estimates into $A'$ we find
\begin{align}
	A'&=\Bigl[1+O\Bigl(\frac{\log N}{\sqrt{N}}\Bigr)\Bigr]\frac{1}{a}\begin{pmatrix}Q\otimes E&\Lambda_{4}\otimes1_{2}\\-\Lambda_{4}\otimes1_{2}&Q^{*}\otimes E\end{pmatrix}.
\end{align}
Reversing the order of the tensor product in $\pf(A'+B')$, we find
\begin{align*}
	h(\lambda,\delta,P,Q)&=\Big[1+O\Bigl(\frac{\log N}{\sqrt{N}}\Bigr)\Bigr]\nonumber\\
	&\times\pf\begin{pmatrix}
	0&a^{-1}Q&(1+a^{-1})\Lambda_{4}-\lambda&0\\
	a^{-1}Q&0&0&(1+a^{-1})\Lambda_{4}-\bar{\lambda}\\
	-(1+a^{-1})\Lambda_{4}-\lambda&0&0&(1+a^{-1})Q^{*}\\
	0&-(1+a^{-1})\Lambda_{4}-\bar{\lambda}&(1+a^{-1})Q^{*}&0
	\end{pmatrix}\\
	&=\Bigl[1+O\Bigl(\frac{\log N}{\sqrt{N}}\Bigr)\Bigr]\det\bigl(a^{-1}Q+\bigl((1+a^{-1})\Lambda_{4}-\lambda\bigr)(Q^{*})^{-1}\bigl((1+a^{-1}\Lambda_{4}-\bar{\lambda}\bigr)\bigr)\bigr)\det Q^{*}.
\end{align*}
When $Q\in\Gamma_{c}$, we have
\begin{align*}
	Q&=\eta_{\lambda}\begin{pmatrix}0&U\\-U^{T}&0\end{pmatrix}+O\Bigl(\frac{\log N}{\sqrt{N}}\Bigr),\label{eq:Qapprox}
\end{align*}
where $U\in\textup{U}(2)$. Inserting this into $h(\lambda,\delta,Q,P)$ we obtain \eqref{eq:happroxc}
\end{proof}

The remaining integral over $Q$ can be approximated as follows.
\begin{lemma}\label{lem:Qapproxc}
Let $y>c>0$ and $\delta<N^{-1/2}\log N$. Then
\begin{align}
	\int_{\textup{Skew}_{4}(\mbb{C})}e^{-\frac{N}{2}\tr(|Q|^{2}-\eta_{\lambda}^{2})}\pf^{N-4}\begin{pmatrix}Q&\Lambda_{4}\\-\Lambda_{4}&Q^{*}\end{pmatrix}\diff Q&=\Bigl[1++O\Bigl(\frac{1}{\sqrt{N}}\Bigr)\Bigr]\frac{\pi^{7}}{2y^{2}N^{4}}.
\end{align}
\end{lemma}
\begin{proof}
The approximation of this integral can be done following \cite[Lemma 7.4]{osman_bulk_2025}. For convenience we sketch the details below.  After permuting rows and columns, the pfaffian can be written as
\begin{align}
	\pf\begin{pmatrix}Q&\Lambda_{4}\\-\Lambda_{4}&Q^{*}\end{pmatrix}&=\pf(D+E),
\end{align}
where
\begin{align*}
	D&=\begin{pmatrix}0&0&Q_{12}&\lambda\\
	0&0&-\bar{\lambda}&Q_{12}^{*}\\
	-Q_{12}^{T}&\bar{\lambda}&0&0\\
	-\lambda&-\bar{Q}_{12}&0&0\end{pmatrix},\\
	E&=\begin{pmatrix}Q_{11}&0&0&0\\
	0&Q_{22}^{*}&0&0\\
	0&0&Q_{22}&0\\
	0&0&0&Q_{11}^{*}\end{pmatrix}.
\end{align*}
Using
\begin{align*}
	\frac{\pf(D+E)}{\pf D}&=e^{\frac{1}{2}\sum_{n\geq1}\frac{1}{n}\tr(D^{-1}E)^{2}},
\end{align*}
and the approximation for $Q$ in \eqref{eq:Qapprox}, we find
\begin{align*}
	\pf(D+E)&=\det\bigl(|Q_{12}|^{2}+|\lambda|^{2}\bigr)\\
	&\times\exp\Bigl\{\frac{1}{2}\Bigl(\bar{\lambda}^{2}\tr|Q_{11}|^{2}+\lambda^{2}\tr|Q_{22}|^{2}+(1-|\lambda|^{2})\tr(Q_{11}Q_{22}+Q_{11}^{*}Q_{22}^{*})\Bigr)+O\Bigl(\frac{\log^{3}N}{N^{3/2}}\Bigr)\Bigr\}.
\end{align*}
In deriving this we have also changed variables $(Q_{11},Q_{22})\mapsto (UQ_{11}U^{T},\bar{V}Q_{22}V^{*})$, where $Q_{12}=USV^{*}$.

With these approximations, the $Q$-integral factorises into an integral over $Q_{12}$,
\begin{align*}
	I_{1}&:=\int_{\mbb{C}^{2\times2}}\det^{N}(|Q_{12}|^{2}+|\lambda|^{2})e^{-N\tr(|Q_{12}|^{2}-\eta_{\lambda}^{2})}\diff Q_{12},
\end{align*}
and an integral over $(Q_{11},Q_{22})$:
\begin{align*}
	I_{2}&:=\int_{(\textup{Skew}_{2}(\mbb{C}))^{2}}e^{-\frac{N}{2}\tr\bigl((1-\bar{\lambda}^{2})|Q_{11}|^{2}+(1-\lambda^{2})|Q_{22}|^{2}+(1-|\lambda|^{2})(Q_{11}Q_{22}+Q_{11}^{*}Q_{22}^{*})\bigr)}\diff Q_{11}\diff Q_{22}.
\end{align*}
$I_{2}$ is Gaussian and can be directly evaluated:
\begin{align*}
	I_{2}&=\frac{\pi^{2}}{4y^{2}N^{2}}.
\end{align*}
$I_{1}$ can be evaluated by making a singular value decomposition $Q_{12}=U\sqrt{S}V^{*}$ and using Laplace's method:
\begin{align*}
	I_{1}&=\pi^{4}\int_{[0,\infty)^{2}}(s_{1}-s_{2})^{2}(s_{1}+|\lambda|^{2})^{N}(s_{2}+|\lambda|^{2})^{N}e^{-N(s_{1}+s_{2}-2\eta_{\lambda}^{2})}\diff s_{1}\diff s_{2}\\
	&=\Bigl[1+O\Bigl(\frac{1}{\sqrt{N}}\Bigr)\Bigr]\frac{\pi^{4}}{N^{2}}\int_{\mbb{R}^{2}}(s_{1}-s_{2})^{2}e^{-\frac{1}{2}(s_{1}^{2}+s_{2}^{2})}\diff s_{1}\diff s_{2}\\
	&=\Bigl[1+O\Bigl(\frac{1}{\sqrt{N}}\Bigr)\Bigr]\frac{2\pi^{5}}{N^{2}}.
\end{align*}
\end{proof}

By combining the two previous lemmas, we obtain an approximation of $\psi(\lambda,\delta,P)$.
\begin{lemma}\label{lem:psiapproxc}
Let $y>c>0,\,\delta<N^{-1/2}\log N$ and $P\in\Omega_{c}$. Then
\begin{align}
	\psi(\lambda,\delta,P)&=\Bigl[1+O\Bigl(\frac{\log N}{\sqrt{N}}\Bigr)\Bigr]\frac{2^{3}\pi^{7}y^{2}\eta_{\lambda}^{4}}{a^{5}N^{4}}.
\end{align}
\end{lemma}
\begin{proof}
This follows immediately from Lemmas \ref{lem:happroxc} and \ref{lem:Qapproxc}, combined with the estimate
\begin{align}
	\frac{\det^{3/2}P}{\det^{3}(1+P)}&=\Bigl[1+O\Bigl(\frac{\log^{2}N}{N}\Bigr)\Bigr]\frac{1}{a^{3}},
\end{align}
valid for $P\in\Omega_{c}$.
\end{proof}

We can now prove Theorem \ref{thm1} for the GinOE.
\begin{proof}[Proof of Theorem \ref{thm1} for the GinOE]
We first restrict $\delta$ before changing variables $W\mapsto V$. From \eqref{eq:partialSchur2} we observe that the $\delta$-dependence is contained entirely in 
\begin{align}
	\frac{2y\delta}{\sqrt{\delta^{2}+4y^{2}}}e^{-\frac{N}{2}\delta^{2}}f(\lambda,O_{\lambda,\lambda}).
\end{align}
Since $f$ is bounded, the integral over the region $\delta>N^{-1/2}\log N$ is $O(e^{-c\log^{2}N})$ and hence we can restrict to $\delta<N^{-1/2}\log N$. We then use Lemma \ref{lem:Papproxc} we restrict to $P\in\Omega_{c}$. 

When $y>c>0,\,\delta<N^{-1/2}\log N$ and $P\in\Omega_{c}$, we have
\begin{align}
	\phi(\lambda,\delta,P)&=4y^{2}|r|^{2}+\frac{1-|\lambda|^{2}}{a}+O\Bigl(\frac{\log^{3}N}{N^{3/2}}\Bigr).
\end{align}
From the approximation of $\psi(\lambda,\delta,P)$ in Lemma \ref{lem:psiapproxc}, we observe that the dependence on $r$ and $\delta$ is purely Gaussian and can be integrated out:
\begin{align}
	\int_{0}^{\frac{\log N}{\sqrt{N}}}\int_{|r|<\frac{\log N}{\sqrt{N}}}e^{-2Ny^{2}|r|^{2}}\diff r\diff\rho_{y}(\delta)&=\frac{\pi}{N^{2}y^{2}}+O(e^{-c\log^{2}N}).
\end{align}
Recalling the factor of $2a^{2}$ from the Jacobian of $P\mapsto(a,r)$, we have
\begin{align*}
	&\mbb{E}\sum_{n}f\bigl(N^{1/2}(\lambda_{n}-z),N^{-1}\mc{O}_{\lambda_{n},\lambda_{n}}\bigr)\\&=\Bigl[1+O\Bigl(\frac{\log N}{\sqrt{N}}\Bigr)\Bigr]\frac{c'_{N}2^{3}\pi^{7}}{N^{8}}\int_{\mbb{C}^{+}}\int_{0}^{\infty}f(N^{1/2}(\lambda-z),N^{-1}a)\frac{N^{2}\eta_{\lambda}^{4}}{a^{3}}e^{-\frac{N\eta_{\lambda}^{2}}{a}}\diff a\diff \lambda,
\end{align*}
and the result follows after rescaling $a$ by $N\eta_{\lambda}^{2}$, shifting $\lambda$ to $z+N^{-1/2}\lambda$, and using the asymptotic in \eqref{eq:c'} for $c'_N$.
\end{proof}

\subsection{Real Bulk}
In the real bulk we have $y<CN^{-1/2}$ for some fixed $C>0$. The analysis is analogous to the complex bulk but we have to adjust the regions to which we localise the integrals. First we consider the $P$-integral.
\begin{lemma}\label{lem:Papproxr}
Let $\lambda\in\mbb{D}_{+}$, $y<CN^{-1/2},\,\delta<N^{-1/2}\log N$ and 
\begin{align}
	\Omega_{r}&=\Bigl\{(a,r):a>\frac{N}{\log^{2}N}\Bigr\}.\label{eq:Omegar}
\end{align}
Then
\begin{align}
	\int_{\textup{Pos}_{2}(\mbb{R})\setminus\Omega_{r}}\psi(\lambda,\delta,P)e^{-\frac{N}{2}\phi(\lambda,\delta,P)}\diff P&\leq e^{-c\log^{2}N}.
\end{align}
\end{lemma}
The proof is the same as that of Lemma \ref{lem:Papproxc}. Compared with the complex bulk, we retain the restriction on $a$ but drop the restriction on $r$.

By exactly the same argument as in the proof of Lemma \ref{lem:Qapproxc}, we obtain
\begin{lemma}\label{lem:Qapproxr}
Let $\lambda\in\mbb{D}_{+}$, $y<CN^{-1/2}$ and 
\begin{align}
	\Gamma_{r}&:=\Bigl\{Q:\||Q|^{2}-\eta_{x}^{2}\|<\frac{\log N}{\sqrt{N}}\Bigr\}.\label{eq:Gammar}
\end{align}
Then
\begin{align}
	\Bigl|\int_{\textup{Skew}_{4}(\mbb{C})\setminus\Gamma_{r}}h(\lambda,\delta,Q,P)\pf^{N-4}\begin{pmatrix}Q&\Lambda_{4}\\-\Lambda_{4}&Q^{*}\end{pmatrix}e^{-\frac{N}{2}\tr(|Q|^{2}-\eta^{2}_{x})}\diff Q\Bigr|&\leq e^{-c\log^{2}N}.
\end{align}
\end{lemma}
Here again we have $\Gamma_{r}\supset\Gamma_{c}$; this time we drop the restriction on the $2\times2$ blocks of $Q$.

In $\Gamma_{r}$, we have the following approximation for $h$.
\begin{lemma}\label{lem:happroxr}
Let $\lambda\in\mbb{D}_{+}$, $y<CN^{-1/2},\,\delta<N^{-1/2}\log N,\,P\in\Omega_{r}$ and $Q\in\Gamma_{r}$. Let $Q=U\Sigma U^{T}$ be the singular value decomposition of $Q$. Then
\begin{align}
	h(\lambda,\delta,Q,P)&=\Bigl[1+O\Bigl(\frac{\log N}{\sqrt{N}}\Bigr)\Bigr]\det^{2}(U^{*})\nonumber\\
	&\times\pf\Bigl(\frac{\eta^{2}_{\lambda}}{a(1-|r|^{2})}UJU^{T}\otimes\begin{pmatrix}-r&1\\1&-\bar{r}\end{pmatrix}-4y^{2}\Delta(UJU^{T}\otimes R^{T}R)\Delta\Bigr),\label{eq:happroxr}
\end{align}
where
\begin{align}
	J&=\begin{pmatrix}0&1_{2}\\-1_{2}&0\end{pmatrix}
\end{align}
and
\begin{align}
	\Delta&=\textup{diag}(0,1,0,1,-1,0,-1,0).
\end{align}
\end{lemma}
\begin{proof}
Recall that
\begin{align*}
	h(\lambda,\delta,P,Q)&=\pf\begin{pmatrix}Q\otimes P^{-1}&\Lambda_{4}\otimes(1+P^{-1})-1_{4}\otimes Z^{T}\\-\Lambda_{4}\otimes(1+P^{-1})+1_{4}\otimes Z&Q^{*}\otimes(1+P^{-1})\end{pmatrix}\\
	&=\pf(Q\otimes P^{-1}+B)\det(Q^{*})\det^{2}(1+P^{-1}),
\end{align*}
where
\begin{align*}
	B&=(\Lambda_{4}\otimes(1+P^{-1})-1_{4}\otimes Z^{T})\Bigl((Q^{*})^{-1}\otimes \frac{P}{1+P}\Bigr)(\Lambda_{4}\otimes(1+P^{-1})-1_{4}\otimes Z).
\end{align*}
Writing $Z=R\Lambda R^{-1}$ and extracting factors of $1_{4}\otimes (R^{-1})^{T}$ on the left and $1_{4}\otimes R^{-1}$ on the right, we have
\begin{align*}
	B'&:=(1_{4}\otimes R^{T})B(1_{4}\otimes R)\\
	&=(2iy\Delta+\Lambda_{4}\otimes R^{T}P^{-1}\bar{L})\Bigl((Q^{*})^{-1}\otimes R^{T}\frac{P}{1+P}R\Bigr)(2iy\Delta+\Lambda_{4}\otimes L^{*}P^{-1}R),
\end{align*}
where we used the identity $2iy\Delta=\Lambda_{4}\otimes1_{2}-1_{4}\otimes\Lambda$. Since $y\leq CN^{-1/2}$ and $P^{-1}<N^{-1}\log^{2}N$, we have
\begin{align*}
	B'&=\Delta((Q^{*})^{-1}\otimes R^{T}R)\Delta+O\Bigl(\frac{\log^{2} N}{N^{3/2}}\Bigr).
\end{align*}
Returning to $h$, using $\pf((1_{4}\otimes R^{T})A(1_{4}\otimes R))=\det^{4}(R)\pf(A)$ and $\det(R)=-i$, we have
\begin{align}
	h(\lambda,\delta,P,Q)&=\det(Q^{*})\pf\Bigl(Q\otimes R^{T}(1+P)^{-1}R+\Delta((Q^{*})^{-1}\otimes R^{T}R)\Delta+O\Bigl(\frac{\log^{2}N}{N^{3/2}}\Bigr)\Bigr).
\end{align}
Here we have again used $P^{-1}<N^{-1}\log^{2}N$ to replace $P^{-1}$ with $(1+P)^{-1}$. In $\Gamma_{r}$, we have
\begin{align*}
	Q&=\eta_{x}UJU^{T}+O\Bigl(\frac{\log N}{\sqrt{N}}\Bigr).
\end{align*}
Inserting this into $h$ and using $\eta^{2}_{x}=\eta^{2}_{\lambda}+O(N^{-1})$, we obtain \eqref{eq:happroxr}.
\end{proof}

In contrast to Lemma \ref{lem:happroxc}, in the real bulk $h$ depends on the singular vectors of $Q$ so cannot be taken outside the $Q$-integral. Instead we have the following approximation.
\begin{lemma}\label{lem:psiapproxr}
Let $y\leq CN^{-1/2},\,\delta<\frac{\log N}{\sqrt{N}}$ and $P\in\Omega_{r}$. Then
\begin{align}
	\psi(\lambda,\delta,P)&=\Bigl[1+O\Bigl(\frac{\log N}{\sqrt{N}}\Bigr)\Bigr]\frac{\pi^{3}e^{-2Ny^{2}}}{2^{3}N^{7}a^{3}(1-|r|^{2})^{3/2}}I\Bigl(r,N^{1/2}\delta,N^{1/2}y,\frac{\sqrt{\delta^{2}+4y^{2}}a}{2Ny\eta_{\lambda}^{2}}\Bigr),\label{eq:psiapproxr}
\end{align}
where $I(r,\delta,y,s)$ is defined in \eqref{eq:I}.
\end{lemma}
\begin{proof}
Let $Q=U\Sigma U^{T}$. Then we have
\begin{align*}
	\pf\begin{pmatrix}Q&\Lambda_{4}\\-\Lambda_{4}&Q^{*}\end{pmatrix}&=\pf(A+B),
\end{align*}
where
\begin{align*}
	A&=\begin{pmatrix}\eta_{x}J&x\\-x&-\eta_{x}J\end{pmatrix},\\
	B&=\begin{pmatrix}\Sigma-\eta_{x}J&iyU^{*}SU\\-iy U^{T}S\bar{U}&-\Sigma+\eta_{x}J\end{pmatrix}.
\end{align*}
By Lemma \ref{lem:Qapproxr}, we can restrict to $Q\in\Gamma_{r}$, where $\|\Sigma-\eta_{x}\|<N^{-1/2}\log N$. We make the change of variable $\Sigma\mapsto\eta_{x}J+(2N\eta_{x}^{2})^{-1/2}\Sigma$, so that
\begin{align*}
	\diff Q&=\Bigl[1+O\Bigl(\frac{\log N}{\sqrt{N}}\Bigr)\Bigr]\frac{2}{N^{3}}(\sigma_{1}-\sigma_{2})^{4}\diff\sigma_{1}\diff\sigma_{2}\diff U.
\end{align*}
Since we also have $y\leq CN^{-1/2}$, we make a Taylor expansion:
\begin{align*}
	\pf(A+B)&=\pf(A)\exp\Bigl\{\frac{1}{2}\tr(A^{-1}B)-\frac{1}{4}\tr((A^{-1}B)^{2})+O\Bigl(\frac{\log^{3}N}{N^{3/2}}\Bigr)\Bigr\}.
\end{align*}
The integral over $\sigma_{i}$ is Gaussian and can be evaluated explicitly (see \cite[Lemma 7.3]{osman_bulk_2025} for the details). Using Lemma \ref{lem:happroxc} to approximate $h$, and the fact that
\begin{align*}
	\frac{\det^{3/2}P}{\det^{3}(1+P)}&=\Bigl[1+O\Bigl(\frac{\log N}{N}\Bigr)\Bigr]\frac{1}{a^{3}(1-|r|^{2})^{3/2}}
\end{align*}
in $\Omega_{r}$, we obtain \eqref{eq:psiapproxr}. The factor $e^{-2Ny^{2}}$ comes from $e^{-2N(\eta_{x}^{2}-\eta_{\lambda}^{2})}$.
\end{proof}

We can now prove Theorem \ref{thm2} for the GinOE.
\begin{proof}[Proof of Theorem \ref{thm2} for the GinOE]
As in the proof for the complex bulk, we restrict to $\delta<N^{-1/2}\log N$ and then $P\in\Omega_{r}$ using Lemma \ref{lem:Papproxr}. When $y<CN^{-1/2}$ and $P\in\Omega_{r}$, we have
\begin{align*}
	\phi(\lambda,\delta,P)&=\frac{4y^{2}|r|^{2}}{1-|r|^{2}}+\frac{\eta_{\lambda}^{2}(\sqrt{\delta^{2}+4y^{2}}+\delta\Re(r))}{ay(1-|r|^{2})}+O\Bigl(\frac{1}{N^{3/2}}\Bigr).
\end{align*}
Let
\begin{align}
	s&=\frac{\sqrt{\delta^{2}+4y^{2}}a}{2yN\eta_{\lambda}^{2}},
\end{align}
so that
\begin{align*}
	\frac{\mc{O}_{\lambda,\lambda}}{1-|\lambda|^{2}}&=Ns.
\end{align*}
Then by Lemma \ref{lem:psiapproxr}, when $P\in\Omega_{r}$ we have
\begin{align*}
	2a^{2}\psi(\lambda,\delta,P)\diff a&=\Bigl[1+O\Bigl(\frac{\log N}{\sqrt{N}}\Bigr)\Bigr]\frac{\pi^{3}e^{-2Ny^{2}}}{2^{4}N^{7}s(1-|r|^{2})^{3/2}}I\bigl(r,N^{1/2}\delta,N^{1/2}y,s\bigr)\diff s,
\end{align*}
where $I$ was defined in \eqref{eq:I}. In terms of $s$, $\Omega_{r}$ becomes \[\Bigl\{s:s>\frac{\delta^{2}+4y^{2}}{2y\log^{2}N}\Bigr\}.\] Approximating the integrand and then extending the domain of $(\delta,s)$ to $\mbb{R}_{+}^{2}$ using the decay of $e^{-\frac{1}{2}\delta^{2}-\frac{N}{2}\phi(\lambda,\delta,P)}$, we have
\begin{align*}
	&\mbb{E}\sum_{n=1}^{N_{\mbb{C}}}f\Bigl(N^{1/2}(\lambda_{n}-x),\frac{\mc{O}_{n,n}}{N(1-|\lambda_{n}|^{2})}\Bigr)=\Bigl[1+O\Bigl(\frac{\log N}{\sqrt{N}}\Bigr)\Bigr]\frac{c'_{N}\pi^{3}}{2^{3}N^{7}}\int_{\mbb{C}_{+}}\int_{0}^{\infty}\int_{0}^{\infty}\int_{\mbb{D}}\\
	&\exp\Bigl\{-\frac{2Ny^{2}}{1-|r|^{2}}-\frac{\delta^{2}+4y^{2}+\delta\sqrt{\delta^{2}+4y^{2}}\Re(r)}{4y^{2}s(1-|r|^{2})}\Bigr\}I\bigl(r,N^{1/2}\delta,N^{1/2}y,s\bigr)\\
	&\times\frac{2y\delta e^{-\frac{1}{2}\delta^{2}}}{s\sqrt{\delta^{2}+4y^{2}}(1-|r|^{2})^{3/2}}f\bigl(N^{1/2}(\lambda-x),s\bigr)\diff r\diff\delta\diff s\diff \lambda,
\end{align*}
from which the theorem follows after the change of variables $\delta\mapsto N^{-1/2}\delta$ and $\lambda\mapsto x+N^{-1/2}\lambda$.
\end{proof}

\section{Gaussian-Divisible Matrices}\label{sec:gaussiandivisible}
In this section we prove the following proposition which states that the overlap distribution for Gaussian-divisible matrices is universal.
\begin{proposition}\label{prop:gaussdivisible}
Let $X\in\mbb{R}^{N\times N}$ be an i.i.d. matrix and $Y$ an independent $GinOE(N)$ matrix. Fix $z\in\mbb{D}_{+}\cup(-1,1),\,f\in C_{b}(\mbb{C}_{+}\times\mbb{R}_{+})$ and let
\begin{align}
	\mc{L}(A)&=\sum_{n}f\bigl(N^{1/2}(\lambda_{n}(A)-z),N^{-1}\mc{O}_{n,n}(A)\bigr).
\end{align}
Then there is an $\epsilon>0$ and $\omega>0$ such that for $t=N^{-\omega}$ and $A=(1+t)^{-1/2}(X+\sqrt{t}Y)$ we have
\begin{align}
	\mbb{E}\mc{L}(A)&=\mbb{E}\mc{L}(Y)+O(N^{-\epsilon}).
\end{align}
\end{proposition}
By following the computations in \cite{osman_bulk_2025} more closely, one can choose $t=N^{-1/3+\omega}$. With some extra effort, this can be brought down to the optimal $t=N^{-1+\omega}$. Such improvements are needed to treat sparse matrices. For brevity, we do not pursue this here.

The proof of Proposition \ref{prop:gaussdivisible} proceeds by the method of partial Schur decomposition and involves computations very similar to those in \cite{osman_bulk_2025}. For this reason we only present the main steps. Moreover, we will use a streamlined argument to avoid some computation. The argument goes as follows: if we can show that the conditional expectation
\begin{align}
	\mbb{E}\Bigl[\mc{L}\bigl((1+t)^{-1/2}(X+\sqrt{t}Y)\bigr)\big|X\Bigr]
\end{align}
can be approximated by a function of traces of resolvents of the Hermitisation of $X$, then Proposition \ref{prop:gaussdivisible} follows immediately from local laws. In other words, we do not need to explicitly evaluate the expectation.

We split this section into three subsections. In Section \ref{sec:definitions} we state several definitions and preliminary lemmas, and in Section \ref{sec:proof} we use these to prove Proposition \ref{prop:gaussdivisible}. The proofs of the lemmas are then given in Section \ref{sec:nu}.

\subsection{Preliminaries}\label{sec:definitions}
Recall that $\textup{O}(n,m)$ denotes the Stiefel manifold of partial isometries $U\in\mbb{R}^{n\times m}$, and let $\diff U$ denote the unnormalised Haar measure on $\textup{O}(n,m)$. For $U\in\textup{O}(N,m)$, let $U_{\perp}\in\textup{O}(N,N-m)$ denote the projection onto the space complementary to $U$, i.e.
\begin{align}
	U^{T}U_{\perp}&=U_{\perp}^{T}U=0.\label{eq:Uperp}
\end{align}
For $X\in\mbb{R}^{N\times N}$, let $X^{(U)}\in\mbb{R}^{(N-m)\times(N-m)}$ denote the projection of $X$ onto $U_{\perp}$, i.e.
\begin{align}
	X^{(U)}&:=U_{\perp}^{T}XU_{\perp}.
\end{align}
For $V\in\textup{O}(N-m,l)$, we denote by $X^{(U,V)}\in\mbb{R}^{(N-m-l)\times(n-m-l)}$ the projection of $X^{(U)}$ onto $V_{\perp}$, i.e.
\begin{align}
	X^{(U,V)}&:=V_{\perp}^{T}X^{(U)}V_{\perp}.
\end{align}
The following lemma gives a useful formula for resolvents of projections (see \cite[Lemma 3.1]{osman_bulk_2025}).
\begin{lemma}\label{lem:compression}
Let $U=(U,U_{\perp})\in\textup{U}(n)$, where $U\in\mbb{C}^{n\times m}$ and $U_{\perp}\in\mbb{C}^{n\times(n-m)}$. Let $A\in\mbb{C}^{n\times n}$, $G=A^{-1}$ and $G^{(U)}=(U_{\perp}^{*}AU_{\perp})^{-1}$. Then
\begin{align}
	U_{\perp}G^{(U)}U_{\perp}^{*}&=G-GU(U^{*}GU)^{-1}U^{*}G.\label{eq:compression}
\end{align}

\end{lemma}

For $\lambda\in\mbb{C}$, define
\begin{align}
	X_{\lambda}&:=X-\lambda,\\
	W_{\lambda}&=\begin{pmatrix}0&X_{\lambda}\\X_{\lambda}^{*}&0\end{pmatrix},
\end{align}
and
\begin{align}
	G_{\lambda}(w)&=(W_{\lambda}-w)^{-1}\\
	&=\begin{pmatrix}w\wt{H}_{\lambda}(w)&X_{\lambda}H_{\lambda}(w)\\H_{\lambda}(w)X^{*}_{\lambda}&wH_{\lambda}(w)\end{pmatrix},
\end{align}
where
\begin{align}
	H_{\lambda}(w)&=(|X^{*}_{\lambda}|^{2}-w^{2})^{-1},\\
	\wt{H}_{\lambda}(w)&=(|X_{\lambda}|^{2}-w^{2})^{-1}.
\end{align}
We also need the following tensorised versions: for $A\in\mbb{C}^{m\times m}$, define
\begin{align}
	\mc{X}(A)&:=1_{m}\otimes X-A^{*}\otimes1_{N},\label{eq:mcX}\\
	\mc{W}(A)&:=\begin{pmatrix}0&\mc{X}(A)\\\mc{X}(A)^{*}&0\end{pmatrix},
\end{align}
and
\begin{align}
	\mc{G}(w,A)&:=\bigl(\mc{W}(A)-w\Bigr)^{\!-1}\\
	&=\begin{pmatrix}
	w\wt{\mc{H}}(w,A)&\mc{X}(A)\mc{H}(w,A)\\
	\mc{H}(w,A)\mc{X}(A)^{*}&w\mc{H}(w,A)\end{pmatrix},
\end{align}
where
\begin{align}
	\mc{H}(w,A)&:=\bigl(|\mc{X}(A)^{*}\bigr|^{2}-w^{2}\bigr)^{\!-1},\\
	\wt{\mc{H}}(w,A)&:=\bigl(|\mc{X}(A)\bigr|^{2}-w^{2}\bigr)^{\!-1}.
\end{align}
We denote by $\mc{X}^{(U)},\mc{G}^{(U)},$ etc. the matrices obtained by replacing $X$ and $1_{N}$ by $X^{(U)}$ and $1_{N-m}$ respectively in the relevant definitions. For an invertible $P\in\mbb{C}^{m\times m}$, we also define
\begin{align}
	A_{P}&:=P^{-1}AP.
\end{align}
In the rest of this section we always work on the event that $X\in\mc{X}_{N}(\omega,\gamma)$ where $\mc{X}_{N}(\omega,\gamma)$ is defined in \cite[Definition 2.1]{osman_bulk_2025}. This event provides the necessary estimates on traces of $G_{z}(w)$ for the computations below. By single and two resolvent local laws (see e.g. \cite{alt_inhomogeneous_2018, cipolloni_central_2023}), an i.i.d. matrix belongs to $\mc{X}_{N}(\omega,\gamma)$ with probability at least $1-N^{-D}$ for any $D>0$ (this is the content of \cite[Lemma 9.4]{osman_bulk_2025}).

We now define two probability measures on $\textup{O}(n,m)$. For both definitions, we will need the parameter $\eta^{2}_{\lambda}$ which solves
\begin{align}
	t\Tr{H_{\lambda}(i\eta_{\lambda})}&=1.\label{eq:eta}
\end{align}
We will drop the argument of resolvents evaluated at $\eta_{\lambda}$, e.g. we write $G_{\lambda}$ and $H_{\lambda}$ for $G_{\lambda}(i\eta_{\lambda})$ and $H_{\lambda}(i\eta_{\lambda})$. The following properties of $\eta_{\lambda}$ will be important.
\begin{lemma}\label{lem:eta}
Fix $|\lambda|<1$ and let $\eta_{\lambda}$ be defined by \eqref{eq:eta}. Then
\begin{align}
	ct\leq\eta_{\lambda}\leq Ct
\end{align}
and
\begin{align}
	\eta_{\lambda}^{2}\Tr{H_{\lambda}\wt{H}_{\lambda}}\geq\frac{Ct}{t+y^{2}}.
\end{align}
\end{lemma}
\begin{proof}
See \cite[Lemmas 3.5 and 9.4]{osman_bulk_2025}.
\end{proof}
We also define
\begin{align}
	\sigma_{\lambda}&=\eta_{\lambda}^{2}\Tr{H_{\lambda}\wt{H}_{\lambda}}+\frac{|\Tr{H^{2}_{\lambda}X_{\lambda}^{T}}|^{2}}{\Tr{H^{2}_{\lambda}}},\label{eq:sigma}
\end{align}
and
\begin{align}
	\tau_{\lambda}&=\eta_{\lambda}^{2}\Tr{H_{\bar{\lambda}}\wt{H}_{\lambda}}+\frac{|\Tr{H_{\bar{\lambda}}H_{\lambda}X_{\lambda}^{T}}|^{2}}{\Tr{H_{\lambda}H_{\bar{\lambda}}}}.\label{eq:tau}
\end{align}
Note that this $\tau_{\lambda}$ differs slightly from that defined in \cite[Appendix B]{osman_bulk_2025}.

The first measure $\mu$ is defined on $\textup{O}(N,2)$ by
\begin{align}
	\diff\mu(U;\lambda,\delta)&=\Bigl(\frac{N}{2\pi t}\Bigr)^{\!N-3/2}\frac{e^{-\frac{N}{t}\eta_{\lambda}^{2}}\det(|X-\lambda|^{2}+\eta^{2}_{\lambda})}{K_{\mu}(\lambda,\delta)}\exp\Bigl\{-\frac{N}{2t}\Bigl\|\mc{X}(Z)\textup{vec}(U)\Bigr\|^{2}\Bigr\}\diff U,\label{eq:mu}
\end{align}
where $K_{\mu}(\lambda,\delta)$ is the normalisation. We denote by $\mbb{E}_{\mu}$ the expectation with respect to $\mu$. This measure has been studied in \cite[Section 8]{osman_bulk_2025}. The relevant properties of $\mu$ are collected in the following.
\begin{lemma}[Lemmas 8.6 and 8.9 in \cite{osman_bulk_2025}]\label{lem:Kmu}
If $\delta>N^{-1/2}\log N$, then
\begin{align}
	K_{\mu}(\lambda,\delta)&\leq e^{-c\log^{2}N}.
\end{align}
If $\delta<N^{-1/2}\log N$ then
\begin{align}
	K_{\mu}(\lambda,\delta)&=\Bigl[1+O\Bigl(\frac{\log^{2}N}{\sqrt{Nt^{C}}}\Bigr)\Bigr]\frac{2}{t^{3/2}\Tr{H^{2}_{\lambda}}^{1/2}\Tr{H_{\lambda}H_{\bar{\lambda}}}}e^{-\frac{N\tau_{\lambda}}{2}\delta^{2}}.\label{eq:Kmu}
\end{align}
\end{lemma}
Note that the exponent in \eqref{eq:Kmu} is slightly different to that in \cite[Lemma 8.9]{osman_bulk_2025} due to our different definition of $\tau_{\lambda}$.

\begin{lemma}[Lemmas 8.7 and 8.10 in \cite{osman_bulk_2025}]\label{lem:muconc}
Let $\lambda\in\mbb{D}_{+}$, $\delta<N^{-1/2}\log N$, $U=(\mbf{u}_{1},\mbf{u}_{2})\sim\mu$ and $M\in\mbb{M}_{N}(\mbb{R})$. If $y<CN^{-1/2}$ or $y>c>0$, then
\begin{align}
	\mbf{u}_{i}^{T}M\mbf{u}_{i}&=\frac{t}{2}\Tr{(H_{\lambda}+H_{\bar{\lambda}})M}+O_{\prec}\Bigl(\frac{\|M\|}{\sqrt{Nt^{C}}}\Bigr),\quad i=1,2,\\
	\mbf{u}_{1}^{T}M\mbf{u}_{2}&=\frac{t}{2i}\Tr{(H_{\lambda}-H_{\bar{\lambda}})M}+O_{\prec}\Bigl(\frac{\|M\|}{\sqrt{Nt^{C}}}\Bigr).
\end{align}
\end{lemma}

Now let $U\sim\mu$ and define 
\begin{align}
	B&=U_{\perp}^{T}X^{T}U\in\mbb{R}^{(N-2)\times2}.\label{eq:B}
\end{align}
For $P\in\mbb{R}^{2\times2}$, the second measure $\nu$ is defined on $\textup{O}(N-2,2)$ by
\begin{align}
	\diff\nu(V;\lambda,\delta,P,U)&:=\Bigl(\frac{N}{2\pi t}\Bigr)^{\!N-7/2}\frac{e^{-\frac{N}{t}\eta_{\lambda}^{2}}\det(|X^{(U)}-\lambda|^{2}+\eta^{2}_{\lambda})}{K_{\nu}(\lambda,\delta,P,U)}\det^{(N-5)/2}\Bigl(\frac{P}{1+P}\Bigr)\nonumber\\
	&\times\exp\Bigl\{-\frac{N}{2t}\Bigl\|\mc{X}^{(U)}(Z_{\sqrt{1+P}})^{T}\textup{vec}\Bigl(V\sqrt{\frac{P}{1+P}}\Bigr)-\textup{vec}\Bigl(B\frac{1}{\sqrt{1+P}}\Bigr)\Bigr\|^{2}\Bigr\}\diff V,\label{eq:nu}
\end{align}
where $K_{\nu}(\lambda,\delta,P,U)$ is the normalisation. We denote by $\mbb{E}_{\nu}$ the expectation with respect to $\nu$. Note that $\nu$ depends on $\mu$ so we first have to take the expectation with respect to $\nu$.

For the following two lemmas concerning $\nu$, we define the set
\begin{align}
	\Omega'&=\Bigl\{(a,r)\in\mbb{R}_{+}\times\mbb{C}:a>\frac{Nt}{\log^{2}N},\,\frac{y|r|}{\sqrt{1-|r|^{2}}}<\frac{\log N}{\sqrt{Nt^{C}}}\Bigr\}.\label{eq:Omega'}
\end{align}
This should be compared with \eqref{eq:Omegac} and \eqref{eq:Omegar}.
\begin{lemma}\label{lem:Kapprox}
Let $\lambda\in\mbb{D}_{+}$, $\delta<N^{-1/2}\log N$ and $(a,r)\in\Omega'$. Then
\begin{align}
	K_{\nu}(\lambda,\delta,P,U)&=\Bigl[1+O\Bigl(\frac{1}{\sqrt{Nt^{C}}}\Bigr)\Bigr]\frac{2}{t^{3/2}\Tr{H_{\lambda}^{2}}^{1/2}\Tr{H_{\lambda}H_{\bar{\lambda}}}}\nonumber\\
	&\times\exp\Bigl\{-\frac{N\eta^{2}_{\lambda}}{2t^{2}\sigma_{\lambda}}\tr(1+P)^{-1}-\frac{2N\tau_{\lambda} y^{2}|r|^{2}}{1-|r|^{2}}\Bigr\}.\label{eq:Kapprox}
\end{align}
\end{lemma}

We also have concentration for quadratic forms in $\textup{vec}(V)$.  It is more convenient to consider the shifted matrix $\hat{V}\in\mbb{R}^{(N-2)\times 2}$, defined by

\begin{align}
	\textup{vec}{\hat{V}}&:=\textup{vec}(V)-\Bigl(\sqrt{\frac{1+P}{P}}\otimes1_{N}\Bigr)\wt{\mc{H}}^{(U)}(Z_{\sqrt{1+P}})\mc{X}^{(U)}(Z_{\sqrt{1+P}})\textup{vec}(B(1+P)^{-1/2}).\label{eq:vhat}
\end{align}

\begin{lemma}\label{lem:nuconc}
Let $\lambda\in\mbb{D}_{+},\,\delta<N^{-1/2}\log N,\,(a,r)\in\Omega'$ and $M\in\mbb{M}_{N-2}(\mbb{C})$. Then
\begin{align}
	\mbf{\hat{v}}_{i}^{T}M\mbf{\hat{v}}_{i}&=\frac{t}{2}\Tr{(\wt{H}^{(U)}_{\bar{\lambda}}+\wt{H}^{(U)}_{\lambda})M}+O_{\prec}\Bigl(\frac{\|M\|}{\sqrt{Nt^{C}}}\Bigr),\quad i=1,2,\label{eq:nuconc1}\\
	\mbf{\hat{v}}_{1}^{T}M\mbf{\hat{v}}_{2}&=\frac{t}{2i}\Tr{(\wt{H}^{(U)}_{\bar{\lambda}}-\wt{H}^{(U)}_{\lambda})M}+O_{\prec}\Bigl(\frac{\|M\|}{\sqrt{Nt^{C}}}\Bigr).\label{eq:nuconc2}
\end{align}
\end{lemma}

\subsection{Proof of Proposition \ref{prop:gaussdivisible}}\label{sec:proof}
The proof begins with an integral formula for the overlap distribution, i.e. a Gaussian-divisible analogue of Lemma \ref{lem:Fformula}. We first make some additional definitions in order to state the formula. Define
\begin{align}
	\sigma_{\lambda}(U)&:=\frac{\det\bigl(|X^{(U)}-\lambda|^{2}+\eta^{2}\bigr)}{\det\bigl(|X-\lambda|^{2}+\eta^{2}\bigr)}.
\end{align}
Let

\begin{align}
	A_{1}(Q,P,U)&=\begin{pmatrix}Q\otimes1_{N-2}&-1_{4}\otimes (X^{(U)})^{T}+\Lambda_{4}\otimes1_{N-2}\\1_{4}\otimes X^{(U)}-\Lambda_{4}\otimes1_{N-2}&Q^{*}\otimes1_{N-2}\end{pmatrix},\label{eq:A1}\\
	A_{2}(Q,P,U,V)&=\begin{pmatrix}0&-\mc{Z}(P)^{T}\\\mc{Z}(P)&Q^{*}\otimes VPV^{T}\end{pmatrix},\label{eq:A2}
\end{align}
where
\begin{align}
	\mc{Z}(P)&=1_{4}\otimes VP^{1/2}ZP^{1/2}V^{T}-\Lambda_{4}\otimes VPV^{T}+1_{4}\otimes VP^{1/2}B^{T}.
\end{align}
Let
\begin{align}
	\psi(\lambda,\delta,P,U)&=\frac{1}{\det^{11/2}(1+P)}\mbb{E}_{V}\Bigl[\det^{-2}(|X^{(U)}-\lambda|^{2}+\eta_{\lambda}^{2})\nonumber\\
	&\times\int_{\textup{Skew}_{4}(\mbb{C})}e^{-\frac{N}{2t}\tr(|Q|^{2}-\eta^{2}_{\lambda})}\pf\bigl(A_{1}(Q,P,U)+A_{2}(Q,P,U,V)\bigr)\diff Q\Bigr],
\end{align}
and
\begin{align}
	\phi(\lambda,\delta,P,U)&=-\frac{1}{N}\log K_{\nu}(\lambda,\delta,P,U).
\end{align}
Note that $\psi(\lambda,\delta,P,U)$ and $\phi(\lambda,\delta,P,U)$ are the analogues of \eqref{eq:psi} and \eqref{eq:phi} respectively, to which they reduce when we set $X=0$ and $t=1$. The following lemma, which gives an integral formula for the overlap distribution, is the Gaussian-divisible analogue of Lemma \ref{lem:Fformula}.
\begin{lemma}\label{lem:formula2}
Let $f:\mbb{C}\times\mbb{R}_{+}\to\mbb{C}$ be measurable. Then
\begin{align}
	\mbb{E}\sum_{n=1}^{N_{\mbb{C}}}f(\lambda_{n},\mc{O}_{n,n})&=\Bigl(\frac{N}{2\pi t}\Bigr)^{\!9}\int_{\mbb{C}_{+}}\int_{0}^{\infty}\int_{\textup{Pos}_{2}(\mbb{R})}\frac{2y\delta }{\sqrt{\delta^{2}+4y^{2}}}K_{\mu}(\lambda,\delta)\nonumber\\
	&\times \mbb{E}_{\mu}\Bigl[\sigma^{2}_{\lambda}(U)e^{-N\phi(\lambda,\delta,P,U)}\psi(\lambda,\delta,P,U)f(\lambda,\mc{O}_{\lambda,\lambda})\Bigr]\diff P\diff\delta\diff \lambda,
\end{align}
where
\begin{align}
	\mc{O}_{\lambda,\lambda}\equiv\mc{O}_{\lambda,\lambda}(\delta,P)=\frac{b+c}{2y}\cdot\frac{c(1+p_{1})+b(1+p_{2})}{2y}.
\end{align}
\end{lemma}
The proof is analogous to the proof of Lemma \ref{lem:Fformula}. We only want to note the intermediate formula (compare with \eqref{eq:partialSchur2})
\begin{align}
	\mbb{E}\sum_{n=1}^{N_{\mbb{C}}}f(\lambda_{n},\mc{O}_{n,n})&=\Bigl(\frac{N}{2\pi t}\Bigr)^{\!N-1/2}\int_{\mbb{C}_{+}}\int_{0}^{\infty}\int_{\mbb{R}^{(N-2)\times2}}\frac{2y\delta}{\sqrt{\delta^{2}+4y^{2}}}K_{\mu}(\lambda,\delta)\nonumber\\
	&\times\mbb{E}_{\mu}\Bigl[e^{-\frac{N}{2t}\tr|W-B|^{2}}\mbb{E}_{Y}\Bigl[f(\lambda,\mc{O}_{\lambda,\lambda})|\det(X^{(U)}+\sqrt{t}Y-\lambda)|^{2}\Bigr]\Bigr]\diff W\diff \delta\diff\lambda,\label{eq:intermediate}
\end{align}
where $Y\sim\sqrt{\frac{N}{N-2}}GinOE(N-2)$, which will be used to restrict $\delta$ to the region $\delta<N^{-1/2}\log N$.

We now restrict the integral over $P$ to $\Omega'$ from \eqref{eq:Omega'} (cf. Lemmas \ref{lem:Papproxc} and \ref{lem:Papproxr}).
\begin{lemma}\label{lem:Papprox}
Let $\delta<N^{-1/2}\log N$. Then we have
\begin{align}
	\int_{\textup{Pos}_{2}(\mbb{R})\setminus\Omega'}\psi(\lambda,\delta,P,U)e^{-\frac{N}{2}\phi(\lambda,\delta,P,U)}\diff P\leq e^{-c\log^{2}N}.
\end{align}
\end{lemma}
\begin{proof}
Lemmas \ref{lem:Kformula} and \ref{lem:h} below give an upper bound for $K_{\nu}$, which, in terms of $\phi$, becomes the lower bound
\begin{align*}
	\phi(\lambda,\delta,P,U)&\geq\frac{\eta_{\lambda}^{2}}{2t}\bigl(\tr(1+P)^{-1}+q(P,U)\bigr)+\frac{1}{2}\Tr{\log\Bigl(1+\frac{4y^{2}|r^{2}\eta_{\lambda}^{2}}{1-|r|^{2}}H^{(U)}_{\bar{\lambda}}\wt{H}^{(U)}_{\lambda}\Bigr)}-\frac{C\log N}{N}
\end{align*}
(see Lemma \ref{lem:Kformula} for the definition of $q(P,U)$). Since $q(P,U)\geq0$ and $\eta_{\lambda}\geq ct$, if $a<\frac{cNt}{\log^{2}N}$ then $\phi(\lambda,\delta,P,U)>c\log^{2}N$. Similarly, since \[\eta_{\lambda}^{2}\Tr{H^{(U)}_{\bar{\lambda}}\wt{H}^{(U)}_{\lambda}}\geq ct,\] if $\frac{y|r|}{\sqrt{1-|r|^{2}}}>\frac{\log N}{\sqrt{Nt^{C}}}$ then $\phi(\lambda,\delta,P,U)\geq c\log^{2}N$. Since $\psi(\lambda,\delta,P,U)$ is a rational function of $a$ and $r$, it is bounded by at most $N^{C}$, which gives the desired bound.
\end{proof}

The rest of the work is to show that in the restricted integration domains we can approximate the integrands by functions of traces of resolvents. The following approximation for $\phi$ is a direct consequence of Lemma \ref{lem:Kapprox}.
\begin{align}
	\phi(\lambda,\delta,P,U)&=\frac{\eta_{\lambda}^{2}}{t^{2}\sigma_{\lambda}}\tr(1+P)^{-1}-\frac{2N\tau_{\lambda}y^{2}|r|^{2}}{1-|r|^{2}}-\log\frac{2}{t^{3/2}\Tr{H^{2}_{\lambda}}^{1/2}\Tr{H_{\lambda}H_{\bar{\lambda}}}}\nonumber\\&+O\Bigl(\frac{1}{N^{3/2}t^{C}}\Bigr).\label{eq:phiapprox}
\end{align}

To approximate $\psi$, we proceed in two steps. First we restrict the integral over $Q$ as in Lemmas \ref{lem:Qapproxc} and \ref{lem:Qapproxr}. For this we recall the sets $\Gamma_{c}$ and $\Gamma_{r}$ defined in \eqref{eq:Gammac} and \eqref{eq:Gammar}.
\begin{lemma}\label{lem:Qapprox}
If $y>c>0$, then
\begin{align}
	\Bigl|\int_{\textup{Skew}_{4}(\mbb{C})\setminus\Gamma_{c}}e^{-\frac{N}{2t}\tr|Q|^{2}}\pf\bigl(A_{1}(Q)+A_{2}(Q)\bigr)\diff Q\Bigr|&\leq e^{-c\log^{2}N}.
\end{align}
If $y<CN^{-1/2}$, then
\begin{align}
	\Bigl|\int_{\textup{Skew}_{4}(\mbb{C})\setminus\Gamma_{r}}e^{-\frac{N}{2t}\tr|Q|^{2}}\pf\bigl(A_{1}(Q)+A_{2}(Q)\bigr)\diff Q\Bigr|&\leq e^{-c\log^{2}N}.
\end{align}
\end{lemma}
\begin{proof}
The argument is again based on Fisher's inequality and closely follows \cite[Lemmas 7.3 and 7.4]{osman_bulk_2025}, so we only give a sketch. Let $W\in\textup{O}(N-2,N-6)$ project onto the orthogonal complement of the span of the columns of $V$ and $B$, so that $W^{T}V=W^{T}B=0$. By Fisher's inequality we have
\begin{align}
	|\pf(A_{1}+A_{2})|&=\det^{1/4}(|A_{1}+A_{2}|^{2})\nonumber\\
	&\leq\det^{1/4}\bigl((1_{8}\otimes W^{T})|A_{1}|^{2}(1_{8}\otimes W)\bigr)\times\textup{polynomial of fixed degree}.\label{eq:pf1}
\end{align}
Let
\begin{align*}
	\mc{Y}&:=(1_{4}\otimes W^{T})|1_{4}\otimes X^{(U)}-\Lambda_{4}\otimes1_{N-2}|^{2}(1_{4}\otimes W),\\
	\wt{\mc{Y}}&=(1_{4}\otimes W^{T})|1_{4}\otimes (X^{(U)})^{T}-\Lambda_{4}\otimes1_{N-2}|^{2}(1_{4}\otimes W).
\end{align*}
Then the first factor in \eqref{eq:pf1} is
\begin{align*}
	\det^{1/4}\begin{pmatrix}|Q|^{2}\otimes1_{N-6}+\wt{\mc{Y}}&(\Lambda_{4}Q-Q\Lambda_{4}^{*})\otimes1_{N-6}\\
	(Q^{*}\Lambda_{4}^{*}-\Lambda_{4}Q^{*})\otimes1_{N-6}&|Q^{*}|^{2}\otimes1_{N-6}+\mc{Y}\end{pmatrix}
\end{align*}
We can bound this by repeated application of Fisher's inequality as in \cite[Lemmas 7.3 and 7.4]{osman_bulk_2025}. We omit the details, except to note that we use 
\begin{align*}
	\Tr{\bigl(W^{T}|X^{(U)}-\lambda|^{2}W+\eta^{2}\Bigr)^{\!-1}}&=\Tr{H^{(U)}_{\lambda}(i\eta)}+O\Bigl(\frac{1}{N\eta^{2}}\Bigr)
\end{align*}
to estimate traces of resolvents, which follows from the identity in Lemma \ref{lem:compression}.
\end{proof}

In $\Gamma_{c}\cup\Gamma_{r}$, we can factorise the Pfaffian as follows:
\begin{align}
	\pf(A_{1}+A_{2})&=\pf(A_{1})F,
\end{align}
where
\begin{align}
	F&:=\frac{\pf(A_{1}+A_{2})}{\pf(A_{1})}.\label{eq:F}
\end{align}
\begin{lemma}\label{lem:F}
There is a rational function $\wt{F}$ of finite degree such that
\begin{align}
	F&=\Bigl[1+O_{\prec}\Bigl(\frac{1}{\sqrt{Nt^{C}}}\Bigr)\Bigr]\wt{F}\bigl(\{\Tr{G_{\lambda}M_{i}},\,\Tr{G_{\lambda}M_{i}G_{\bar{\lambda}}M_{j}},\,\Tr{G_{\lambda}M_{i}G_{\bar{\lambda}}M_{j}}\}\bigr),
\end{align}
where 
\begin{align}
	M_{i}\in\Biggl\{\begin{pmatrix}1_{N}&0\\0&\pm1_{N}\end{pmatrix},\,\begin{pmatrix}0&1_{N}\\\pm 1_{N}&0\end{pmatrix}\Biggr\}.
\end{align}
\end{lemma}
\begin{proof}
Recall the definition of $A_{2}$:
\begin{align*}
	A_{2}&=\begin{pmatrix}0&-\mc{Z}(P)^{T}\\
	\mc{Z}(P)&Q^{*}\otimes VPV^{T}\end{pmatrix},
\end{align*}
where
\begin{align*}
	\mc{Z}(P)&=1_{4}\otimes VP^{1/2}ZP^{1/2}V^{T}-\Lambda_{4}\otimes VPV^{T}+1_{4}\otimes VP^{1/2}B^{T}.
\end{align*}
We can rewrite this as
\begin{align}
	A_{2}&=DED^{T},
\end{align}
where
\begin{align*}
	D&=\begin{pmatrix} (1_{4}\otimes VP^{1/2})(1_{4}\otimes Z^{T}-\Lambda_{4}\otimes1_{2})+1_{4}\otimes B&0\\0&1_{4}\otimes VP^{1/2}\end{pmatrix},\\
	E&=\begin{pmatrix}0&-1_{4}\\1_{4}&Q^{*}\end{pmatrix}\otimes1_{2}.
\end{align*}

We have the following identity for the Pfaffian:
\begin{align}
	F&=\frac{\pf(A_{1}+DED^{T})}{\pf A_{1}}=\pf (E)\pf(E^{-1}+D^{T}A_{1}^{-1}D).
\end{align}
Let
\begin{align*}
	\mbf{H}(Q)&=\bigl(Q\otimes1_{N-2}+(\mc{X}^{(U)}(\Lambda_{4}^{*}))^{T}((Q^{*})^{-1}\otimes1_{N-2})\mc{X}^{(U)}(\Lambda^{*}_{4})\bigr)^{-1},\\
	\wt{\mbf{H}}(Q)&=\bigl(Q^{*}\otimes1_{N-2}+\mc{X}^{(U)}(\Lambda_{4}^{*})(Q^{-1}\otimes1_{N-2})(\mc{X}^{(U)}(\Lambda^{*}_{4}))^{T}\bigr)^{-1},
\end{align*}
where we recall the definition of $\mc{X}(A)$ in \eqref{eq:mcX}, and define
\begin{align}
	\wt{V}&=VP^{1/2}\bar{L}.
\end{align}
The matrix $D^{T}A_{1}^{-1}D$ has the following block decomposition:
\begin{align}
	D^{T}A_{1}^{-1}D&=(1_{8}\otimes R)\begin{pmatrix}M_{11}&M_{12}\\-M^{T}_{12}&M_{22}\end{pmatrix}(1_{8}\otimes R^{T}),
\end{align}
where (recall the definition of $\Delta$ in \eqref{eq:Delta})
\begin{align*}
	M_{11}&=(2iy\Delta(1_{4}\otimes \wt{V}^{T})+1_{4}\otimes B^{T})\mbf{H}^{(U)}(Q)(2iy(1_{4}\otimes \wt{V})\Delta+1_{4}\otimes B),\\
	M_{22}&=(1_{4}\otimes \wt{V}^{T})\wt{\mbf{H}}^{(U)}(Q)(1_{4}\otimes\wt{V}),
\end{align*}
and
\begin{align}
	M_{12}&=(2iy\Delta(1_{4}\otimes\wt{V}^{T})+1_{4}\otimes B^{T})\mbf{H}^{(U)}(Q)(\mc{X}^{(U)}(\Lambda_{4}^{*}))^{T}(1_{4}\otimes\wt{V}).
\end{align}
Since this is a polynomial of finite degree in entries of $A^{-1}_{1}$, we can replace $A_{1}$ by its leading order term $A_{1,0}$ in $\Gamma$, which is either
\begin{align*}
	\begin{pmatrix}\eta_{\lambda}UJU^{T}\otimes1_{N-2}&-1_{4}\otimes (X^{(U)}_{x})^{T}\\1_{4}\otimes X^{(U)}_{x}&-\eta_{\lambda}\bar{U}JU^{*}\otimes1_{N-2}\end{pmatrix},
\end{align*}
if $y<CN^{-1/2}$, or
\begin{align*}
	\begin{pmatrix}0&\eta_{\lambda}U\otimes1_{N-2}&-1_{2}\otimes(X^{(U)}_{\lambda})^{T}&0\\-\eta_{\lambda}U^{T}\otimes1_{N-2}&0&0&-1_{2}\otimes(X^{(U)}_{\bar{\lambda}})^{T}\\1_{2}\otimes X^{(U)}_{\lambda}&0&0&-\eta_{\lambda}\bar{U}\otimes1_{N-2}\\0&1_{2}\otimes X^{(U)}_{\bar{\lambda}}&\eta_{\lambda}U^{*}\otimes1_{N-2}&0\end{pmatrix},
\end{align*}
if $y>c>0$. By permuting rows and columns, we conclude that $F$ is a polynomial of degree at most 8 (one half the rank of $D$) in 
\begin{align}
	\mbf{b}_{i}^{T}H^{(U)}_{w}\mbf{b}_{j},\quad\mbf{b}_{i}^{T}H^{(U)}_{w}(X^{(U)}_{w})^{T}\mbf{v}_{j},\quad\mbf{v}_{i}^{T}\wt{H}^{(U)}_{w}\mbf{v}_{j},\quad\mbf{v}_{i}^{T}H^{(U)}_{w}\mbf{v}_{j},
\end{align}
where $w\in\{\lambda,\,\bar{\lambda}\}$. The expectation with respect to $V$ will eliminate all odd-order terms in $V$, leaving only quadratic forms in $\mbf{b}_{i}$ or $\mbf{v}_{i}$. The latter concentrate by Lemma \ref{lem:nuconc}. For example,
\begin{align*}
	\mbf{\hat{v}}_{1}^{T}H^{(U)}_{\lambda}\mbf{\hat{v}}_{1}&=\frac{t}{2}\Tr{(\wt{H}^{(U)}_{\lambda}+\wt{H}^{(U)}_{\bar{\lambda}})H^{(U)}_{\lambda}}+O_{\prec}\Bigl(\frac{1}{\sqrt{Nt^{C}}}\Bigr)\\
	&=\frac{t}{2}\Tr{(\wt{H}_{\lambda}+\wt{H}_{\bar{\lambda}})H_{\lambda}}+O_{\prec}\Bigl(\frac{1}{\sqrt{Nt^{C}}}\Bigr).
\end{align*}
In the second line we have used the identity in Lemma \ref{lem:compression} to approximate the trace involving $X^{(U)}$ with one involving $X$.

It remains to treat the quadratic forms $\mbf{b}_{i}^{T}Y^{(U)}\mbf{b}_{i}$ for some $Y^{(U)}\in\mbb{M}_{N-2}(\mbb{C})$. For this we again use Lemma \ref{lem:compression}, this time to rewrite such a quadratic form in terms of $U$. For example,

\begin{align*}
	\mbf{b}_{1}^{T}H^{(U)}_{w}(X^{(U)}_{w})^{T}X^{(U)}_{w}H^{(U)}_{w}\mbf{b}_{1}&=\mbf{b}_{1}^{T}H^{(U)}_{w}(1-\eta^{2}_{w}H^{(U)}_{w})\mbf{b}_{1}\\
	&=\mbf{u}_{1}^{T}X_{w}U_{\perp}H^{(U)}_{w}(1-\eta^{2}_{w}H^{(U)}_{w})U_{\perp}^{T}X_{w}^{T}\mbf{u}_{1}.
\end{align*}
The last line can be rewritten in terms of the Hermitisation $W_w$ as
\begin{align*}
	&\begin{pmatrix}\mbf{u}_{1}^{T}&0\\0&0\end{pmatrix}\mbf{U}^{T}W_{w}\mbf{U}_{\perp}\Im(G^{(U)}_{w})(1-\eta_{w}^{2}\Im(G^{(U)}_{w}))\mbf{U}_{\perp}^{T}W_{w}\mbf{U}\begin{pmatrix}\mbf{u}_{1}&0\\0&0\end{pmatrix},
\end{align*}
where $\mbf{U}=1_{2}\otimes U$ and $\mbf{U}_{\perp}=1_{2}\otimes U_{\perp}$. Using Lemma \ref{lem:compression} we obtain a rational expression in terms of $\mbf{U}^{T}G_{w}\mbf{U}$ and $\mbf{U}^{T}G^{2}_{w}\mbf{U}$. For example,
\begin{align}
	\mbf{U}^{T}W_{w}\mbf{U}_{\perp}(G^{(U)}_{w})^{2}\mbf{U}_{\perp}^{T}W_{w}\mbf{U}&=\mbf{U}^{T}W_{w}\bigl(\mbf{U}_{\perp}G^{(U)}_{w}\mbf{U}_{\perp}^{T}\Bigr)^{\!2}W_{w}\mbf{U}\nonumber\\
	&=\mbf{U}^{T}W_{w}\Bigl(G_{w}-G_{w}\mbf{U}(\mbf{U}^{T}G\mbf{U})^{-1}\mbf{U}^{T}G_{w}\Bigr)^{\!2}W_{w}\mbf{U}\nonumber\\
	&=-1+(\mbf{U}^{T}G_{w}\mbf{U})^{-1}\mbf{U}^{T}G^{2}_{w}\mbf{U}(\mbf{U}^{T}G_{w}\mbf{U})^{-1},\label{eq:x}
\end{align}
where the last equality follows by repeatedly applying $W_{w}G_{w}=1+i\eta_{w}G_{w}$.

At this point we use concentration of $\mu$ in Lemma \ref{lem:muconc}. If we define the operator $\mc{S}:\mbb{C}^{N\times N}\to\mbb{C}^{2\times2}$ by
\begin{align}
	\mc{S}(M)&=\frac{t}{2}\begin{pmatrix}\Tr{(H_{\bar{\lambda}}-H_{\lambda})M}&-i\Tr{(H_{\bar{\lambda}}-H_{\lambda})M}\\i\Tr{(H_{\lambda}-H_{\bar{\lambda}})M}&\Tr{(H_{\bar{\lambda}}+H_{\lambda})M}\end{pmatrix},
\end{align}
and the operator $\mc{T}:\mbb{C}^{2N\times2N}\to\mbb{C}^{4\times 4}$ by
\begin{align}
	\mc{T}\Biggl(\begin{pmatrix}A&B\\C&D\end{pmatrix}\Biggr)&=\begin{pmatrix}\mc{S}(A)&\mc{S}(B)\\\mc{S}(C)&\mc{S}(D)\end{pmatrix},
\end{align}
then
\begin{align}
	\mbf{U}^{T}G^{n}_{w}\mbf{U}&=\mc{T}(G^{n}_{w})+O_{\prec}\Bigl(\frac{1}{\sqrt{Nt^{C}}}\Bigr),
\end{align}
and
\begin{align}
	(\mbf{U}^{T}G_{w}\mbf{U})^{-1}&=\Bigl[1+O_{\prec}\Bigl(\frac{1}{\sqrt{Nt^{C}}}\Bigr)\Bigr]\bigl(\mc{T}(G_{w})\bigr)^{-1}.
\end{align}
Replacing $\mbf{U}^{T}G^{n}_{w}\mbf{U}$ in \eqref{eq:x} with its approximation, we observe that the final result is a rational function of resolvent traces as claimed.
\end{proof}

By combining all of the above, we can finish the proof of Proposition \ref{prop:gaussdivisible}.
\begin{proof}[Proof of Proposition \ref{prop:gaussdivisible}]
Since the observable in the expectation value is bounded by $N$, we can work on the event that the estimates in Lemma \ref{lem:eta} hold. We start from the intermediate formula in \eqref{eq:intermediate}. By Lemma \ref{lem:Kmu}, we have
\begin{align*}
	K_{\mu}(\lambda,\delta)&\leq e^{-c\log^{2}N},
\end{align*}
if $\delta>N^{-1/2}\log N$. Thus we can restrict to $\delta<N^{-1/2}\log N$. Now we use the integral formula in Lemma \ref{lem:formula2} and restrict $(a,r)$ to $\Omega'$ using Lemma \ref{lem:Papprox}. In $\Omega'$, $\phi$ is approximated by \eqref{eq:phiapprox}. To approximate $\psi$, we first restrict $Q$ to $\Gamma_{c}\cup\Gamma_{r}$ using Lemma \ref{lem:Qapprox} and then approximate $F$ (defined in \eqref{eq:F}) using Lemma \ref{lem:F}. The integral over $Q$ can be approximated exactly as in \cite[Lemmas 7.3 and 7.4]{osman_bulk_2025}. Finally, the factor $\sigma_{\lambda}(U)$, which is given by
\begin{align*}
	\sigma_{\lambda}(U)&=\Bigl|\det\begin{pmatrix}i\eta_{\lambda}\mbf{U}^{T}\wt{H}_{\lambda}\mbf{U}&\mbf{U}^{T}X_{\lambda}H_{\lambda}\mbf{U}\\\mbf{U}^{T}H_{\lambda}X^{T}_{\lambda}\mbf{U}&i\eta\mbf{U}^{T}H_{\lambda}\mbf{U}\end{pmatrix}\Bigr|,
\end{align*}
is approximated using the concentration of quadratic forms in Lemma \ref{lem:muconc}. Ultimately, we have an approximation in terms of resolvent traces, which are universal by the multi-resolvent local law in \cite[Proposition 4.8]{cipolloni_eigenvalues_2026} (this is stated for complex matrices but the extension to real matrices is straightforward, as noted in \cite[Section S3]{cipolloni_eigenvalues_2026}).
\end{proof}

\subsection{Analysis of $\nu$: Proof of Lemmas \ref{lem:Kapprox} and \ref{lem:nuconc}}\label{sec:nu}
In this subsection we prove Lemmas \ref{lem:Kapprox} and \ref{lem:nuconc} concerning the behaviour of the measure $\nu$ defined in \eqref{eq:nu}. Recall the definition of $(a,r)$:
\begin{align*}
	L^{*}(1+P)L&=a\begin{pmatrix}1&\bar{r}\\r&1\end{pmatrix}.
\end{align*}
It will be convenient to decompose $L^{*}(1+P)L$ as follows:
\begin{align}
	L^{*}(1+P)L&=T^{*}T,
\end{align}
where
\begin{align}
	T&=\sqrt{a}\begin{pmatrix}\sqrt{1-|r|^{2}}&0\\r&1\end{pmatrix}.\label{eq:T}
\end{align}
We also define
\begin{align}
	\mbf{b}(P)&:=\textup{vec}(B\bar{L}\bar{T}^{-1}).\label{eq:vecb}
\end{align}
The reason for these definitions can be seen from the following identity. The proof is deferred to the appendix.
\begin{lemma}\label{lem:det}
We have
\begin{align}
	|\mc{X}(Z_{\sqrt{1+P}})|^{2}&=\bigl((1+P)^{1/2}LT^{-1}\otimes1_{N}\bigr)|\mc{X}(\Lambda_{T^{*}})|^{2}\bigl(TR^{*}(1+P)^{-1/2}\otimes1_{N}\bigr)\\
	&=\bigl((1+P)^{-1/2}RT^{*}\otimes1_{N}\bigr)|\mc{X}(\Lambda_{T^{*}})|^{2}\bigl((T^{*})^{-1}L^{*}(1+P)^{1/2}\otimes1_{N}\bigr).
\end{align}
In particular,
\begin{align}
	\det\bigl(\bigl|\mc{X}\bigl(Z_{\sqrt{1+P}}\bigr)\bigr|^{2}+E\otimes1_{N}\bigr)&=\det\bigl(\bigl|\mc{X}\bigl(\Lambda_{T^{*}}\bigr)\bigr|^{2}+\hat{E}\otimes1_{N}\bigr),\label{eq:det1}
\end{align}
where
\begin{align}
	\hat{E}&=TR^{*}(1+P)^{-1/2}E(1+P)^{1/2}LT^{-1}.
\end{align}
If $E=\eta^{2}_{\lambda}1_{2}$, then $\hat{E}=E$ and
\begin{align}
	\det\bigl(\bigl|\mc{X}\bigl(Z_{\sqrt{1+P}}\bigr)\bigr|^{2}+\eta^{2}_{\lambda}\bigr)&=\det^{2}(|X-\lambda|^{2}+\eta^{2}_{\lambda})\det\Bigl(1+\frac{4y^{2}|r|^{2}\eta^{2}_{\lambda}}{1-|r|^{2}}H_{\bar{\lambda}}\wt{H}_{\lambda}\Bigr).\label{eq:det2}
\end{align}
\end{lemma}

Using the duality formula in \cite[Lemma 3.4]{osman_bulk_2025}, we have the following integral representation of $K_{\nu}$ (see \cite[Lemma 3.6]{osman_universality_2026} for a similar formula).
\begin{lemma}\label{lem:Kformula}
For $A\in\textup{Sym}_{2}(\mbb{R})$, let
\begin{align}
	\hat{A}&\equiv\hat{A}(P)= TR^{*}(1+P)^{-1/2}A(1+P)^{-1/2}RT^{*}.\label{eq:Ahat}
\end{align}
We have
\begin{align}
	K_{\nu}(\lambda,\delta,P,U)&=\Bigl(\frac{N}{2\pi t}\Bigr)^{\!3/2}e^{-\frac{N\eta^{2}_{\lambda}}{2t}\bigl(\tr(1+P)^{-1}+q(P,U)\bigr)}\det^{-1/2}\Bigl(1+\frac{4y^{2}|r|^{2}\eta_{\lambda}^{2}}{1-|r|^{2}}H^{(U)}_{\bar{\lambda}}\wt{H}^{(U)}_{\lambda}\Bigr)\nonumber\\
	&\times\int_{\textup{Sym}_{2}(\mbb{R})}\exp\Bigl\{\frac{iN}{2t}\tr\bigl((1+P)^{-1}PA\bigr)-\frac{iN}{2t}\wt{q}(A,P,U)\Bigr\}g(A,P,U)\diff A,
\end{align}
where
\begin{align}
	q(P,U)&=\mbf{b}(P)^{*}\mc{H}^{(U)}(\Lambda_{T^{*}})\mbf{b}(P),\\
	\wt{q}(A,P,U)&=\mbf{b}(P)^{*}\mc{X}^{(U)}(\Lambda_{T^{*}})^{T}\sqrt{\wt{\mc{H}}^{(U)}(\Lambda_{T^{*}})}\nonumber\\
	&\times\frac{\sqrt{\wt{\mc{H}}^{(U)}(\Lambda_{T^{*}})}(\hat{A}\otimes1_{N-2})\sqrt{\wt{\mc{H}}^{(U)}(\Lambda_{T^{*}})}}{1+i\sqrt{\wt{\mc{H}}^{(U)}(\Lambda_{T^{*}})}(\hat{A}\otimes1_{N-2})\sqrt{\wt{\mc{H}}^{(U)}(\Lambda_{T^{*}})}}\nonumber\\
	&\times\sqrt{\wt{\mc{H}}^{(U)}(\Lambda_{T^{*}})}\mc{X}^{(U)}(\Lambda_{T^{*}})\mbf{b}(P),
\end{align}
and
\begin{align}
	g(A,P,U)&=\det^{-1/2}\Bigl(1+\sqrt{\wt{\mc{H}}^{(U)}(\Lambda_{T^{*}})}(i\hat{A}\otimes1_{N-2})\sqrt{\wt{\mc{H}}^{(U)}(\Lambda_{T^{*}})}\Bigr).
\end{align}
\end{lemma}

First, we show that the integral over $A$ in the above formula for $K_{\nu}$ does not contribute to the large $N$ behaviour.
\begin{lemma}\label{lem:h}
Let
\begin{align}
	f(A)&=\det^{-1/2}\Bigl(1+\sqrt{\wt{H}^{(U)}(Z_{\sqrt{1+P}})}(iA\otimes1_{N-2})\sqrt{\wt{H}^{(U)}(Z_{\sqrt{1+P}})}\Bigr)
\end{align}
and
\begin{align}
	g(\lambda,\delta,P,U)&:=\int_{\textup{Sym}_{2}(\mbb{R})}\exp\Bigl\{\frac{iN}{2t}\tr\bigl((1+P)^{-1}PA\bigr)-\frac{iN}{2t}\wt{q}(A,P,U)\Bigr\}f(A)\diff A.\label{eq:g}
\end{align}
Then
\begin{align}
	|g(\lambda,\delta,P,U)|&\leq \frac{C(\|X\|^{3}+\|Z_{\sqrt{1+P}}\|^{3})}{N^{3/2}}.\label{eq:hbound}
\end{align}
\end{lemma}
\begin{proof}
Observe that
\begin{align*}
	\Im\wt{q}(A,P,U)\leq0,
\end{align*}
and so
\begin{align*}	
	|h(\lambda,\delta,P,U)|&\leq\int_{\textup{Sym}_{2}(\mbb{R})}|f(A)|\diff A.
\end{align*}
Now we have
\begin{align*}
	|f(A)|&\leq\det^{-(N-2)/2}\Biggl(1+\Bigl(\frac{A}{\|\mc{X}^{(U)}(Z_{\sqrt{1+P}})\|^{2}+\eta^{2}_{\lambda}}\Bigr)^{\!2}\Biggr).
\end{align*}
Rescaling $A$, we obtain \eqref{eq:hbound}.
\end{proof}

The matrix $\wt{\mc{H}}^{(U)}$ appearing above is approximated by a block diagonal matrix, as shown in the following.
\begin{lemma}\label{lem:mcH}
Let $\delta<N^{-1/2}\log N$ and $(a,r)\in\Omega'$. Then
\begin{align}
	\wt{\mc{H}}^{(U)}(\Lambda_{T^{*}})&=\begin{pmatrix}\sqrt{\wt{H}^{(U)}_{\bar{\lambda}}}&0\\0&\sqrt{\wt{H}^{(U)}_{\lambda}}\end{pmatrix}\Bigl[1+O\Bigl(\frac{\log N}{\sqrt{Nt^{C}}}\Bigr)\Bigr]\begin{pmatrix}\sqrt{\wt{H}^{(U)}_{\bar{\lambda}}}&0\\0&\sqrt{\wt{H}^{(U)}_{\lambda}}\end{pmatrix}.
\end{align}
\end{lemma}
\begin{proof}
Observe that
\begin{align*}
	(T^{*})^{-1}\Lambda T^{*}&=\begin{pmatrix}\lambda&\frac{2iyr}{1-|r|^{2}}&\bar{\lambda}\end{pmatrix}
\end{align*}
and so
\begin{align*}
	\wt{\mc{H}}^{(U)}(\Lambda_{T^{*}})&=\begin{pmatrix}|X_{\bar{\lambda}}|^{2}+\eta^{2}_{\lambda}&\frac{2iy\bar{r}}{\sqrt{1-|r|^{2}}}X_{\bar{\lambda}}\\-\frac{2iyr}{\sqrt{1-|r|^{2}}}X^{*}_{\bar{\lambda}}&|X_{\lambda}|^{2}+\eta_{\lambda}^{2}+\frac{4y^{2}|r|^{2}}{1-|r|^{2}}\end{pmatrix}^{-1}.
\end{align*}
The lemma now follows from the fact that $\frac{y|r|}{\sqrt{1-|r|^{2}}}<(Nt)^{-1/2}\log N$ for $(a,r)\in\Omega'$.
\end{proof}

This allows us to approximate various quantities that appear in $K_{\nu}$, starting with the following quadratic form.
\begin{lemma}\label{lem:qapprox}
Let $\delta<N^{-1/2}\log N$ and $(a,r)\in\Omega'$. Then
\begin{align}
	\mbf{b}(P)^{T}\mc{H}^{(U)}(\Lambda_{T^{*}})\mbf{b}(P)&=\Bigl[1+O\Bigl(\frac{\log N}{\sqrt{Nt^{C}}}\Bigr)\Bigr]\Bigl(\frac{1}{t\sigma_{\lambda}}-1\Bigr)\tr(1+P)^{-1},
\end{align}
where $\sigma_{\lambda}$ is defined in \eqref{eq:sigma}.
\end{lemma}
\begin{proof}

Define $\mbf{u}_{i}(P)\in\mbb{C}^{N-2},\,i=1,2$ by
\begin{align*}
	\textup{vec}(U\bar{L}\bar{T}^{-1})&=\begin{pmatrix}\mbf{u}_{1}(P)\\\mbf{u}_{2}(P)\end{pmatrix}.
\end{align*}
Note that
\begin{align}
	\|\mbf{u}_{1}(P)\|^{2}+\|\mbf{u}_{2}(P)\|^{2}&=\tr U^{T}U(T^{*})^{-1}L^{*}LT^{-1}\nonumber\\
	&=\tr(1+P)^{-1}.\label{eq:unorm}
\end{align}
By Lemma \ref{lem:mcH} we have
\begin{align}
	\mbf{b}(P)^{*}\mc{H}^{(U)}(\Lambda_{T^{*}})\mbf{b}(P)&=\Bigl[1+O\Bigl(\frac{\log N}{\sqrt{Nt^{C}}}\Bigr)\Bigr]\Bigl(\mbf{u}_{1}(P)^{*}UU^{T}XU_{\perp}H^{(U)}_{\bar{\lambda}}U_{\perp}^{T}X^{T}UU^{T}\mbf{u}_{1}(P)\nonumber\\
	&+\mbf{u}_{2}(P)^{*}UU^{T}XU_{\perp}H^{(U)}_{\lambda}U_{\perp}^{T}X^{T}UU^{T}\mbf{u}_{2}(P)\Bigr).
\end{align}
Note that we have used $1=UU^{T}+U_{\perp}U_{\perp}^{T}$ and $U^{T}U_{\perp}=0$ to insert factors of $UU^{T}$. Let $\mbf{U}=1_{2}\otimes U$. We have the identity
\begin{align*}
	U^{T}XU_{\perp}H^{(U)}_{\lambda}U_{\perp}^{T}X^{T}U&=\Bigl(\frac{1}{\eta_{\lambda}}\Im\bigl(\mbf{U}^{T}W_{\lambda}\mbf{U}_{\perp}G^{(U)}_{\lambda}\mbf{U}_{\perp}W_{\lambda}\mbf{U}\bigr)\Bigr)_{11},
\end{align*}
where $(\cdot)_{11}$ denotes the top left $N\times N$ block. By Lemma \ref{lem:compression}, we have
\begin{align*}
	U^{T}XU_{\perp}H^{(U)}_{\lambda}U_{\perp}^{T}X^{T}U&=\Bigl(\eta^{2}U^{T}\wt{H}_{\lambda}U+(U^{T}X_{\lambda}H_{\lambda}U)(U^{T}H_{\lambda}U)^{-1}(U^{T}H_{\lambda}X_{\lambda}^{*}U)\Bigr)^{\!-1}-1.
\end{align*}
By Lemma \ref{lem:muconc} we have (recall the definitions of $\sigma_{\lambda}$ and $\tau_{\lambda}$ in \eqref{eq:sigma} and \eqref{eq:tau})
\begin{align}
	U^{T}XU_{\perp}H^{(U)}_{\lambda}U_{\perp}^{T}X^{T}U&=\Bigl[1+O_{\prec}\Bigl(\frac{1}{\sqrt{Nt^{C}}}\Bigr)\Bigr]\frac{1}{2}\begin{pmatrix}\sigma^{-1}_{\lambda}+\tau^{-1}_{\lambda}&-i\Bigl(\sigma^{-1}_{\lambda}-\tau^{-1}_{\lambda}\Bigr)\\i\Bigl(\sigma^{-1}_{\lambda}-\tau^{-1}_{\lambda}\Bigr)&\sigma^{-1}_{\lambda}+\tau^{-1}_{\lambda}\end{pmatrix}.\label{eq:sigma_sigma}
\end{align}
If $y<CN^{-1/2}$, then
\begin{align*}
	|\sigma_{\lambda}-\tau_{\lambda}|&\leq\frac{C}{\sqrt{Nt^{C}}},
\end{align*}
so that
\begin{align}
	\mbf{b}(P)^{T}\mc{H}^{(U)}(Z_{\sqrt{1+P}})\mbf{b}(P)&=\Bigl[1+O_{\prec}\Bigl(\frac{1}{\sqrt{Nt^{C}}}\Bigr)\Bigr]\Bigl(\frac{1}{t\sigma_{\lambda}}-1\Bigr)\bigl(\|\mbf{u}_{1}(P)\|^{2}+\|\mbf{u}_{2}(P)\|^{2}\bigr),
\end{align}
and the desired result follows from \eqref{eq:unorm}.

If $y>c>0$ and $(a,r)\in\Omega'$, then 
\begin{align*}
	\mbf{u}_{1}(P)&=\Bigl[1+O_{\prec}\Bigl(\frac{1}{\sqrt{Nt^{C}}}\Bigr)\Bigr]\frac{\mbf{u}_{1}-i\mbf{u}_{2}}{\sqrt{2}},\\
	\mbf{u}_{2}(P)&=\Bigl[1+O_{\prec}\Bigl(\frac{1}{\sqrt{Nt^{C}}}\Bigr)\Bigr]\frac{\mbf{u}_{1}+i\mbf{u}_{2}}{\sqrt{2}}.
\end{align*}
Computing the inner product with the matrix in \eqref{eq:sigma_sigma}, we again obtain the desired result.
\end{proof}

We now come to the proof of the asymptotic formula for $K_{\nu}$ in Lemma \ref{lem:Kapprox}.
\begin{proof}[Proof of Lemma \ref{lem:Kapprox}]

Consider the integral over $A$ (see \eqref{eq:g}). Using the inequality
\begin{align*}
	|\det^{-1}(1+iH)|&\leq\exp\Bigl\{-\frac{\tr H^{2}}{2(1+\|H\|^{2})}\Bigr\},
\end{align*}
and Lemma \ref{lem:mcH}, we have
\begin{align*}
	&\Bigl|\det^{-1/2}\Bigl(1+i\sqrt{\wt{H}^{(U)}(\Lambda_{T^{*}})}(\hat{A}\otimes1_{N-2})\sqrt{\wt{H}^{(U)}(\Lambda_{T^{*}})}\Bigr)\Bigr|\\
	&\leq\exp\Bigl\{-\frac{c}{1+\|A\|^{2}/\eta^{4}_{\lambda}}\tr(\hat{A}\otimes1_{N-2})\begin{pmatrix}\wt{H}_{\bar{\lambda}}&0\\0&\wt{H}_{\lambda}\end{pmatrix}(\hat{A}\otimes1_{N-2})\begin{pmatrix}\wt{H}_{\bar{\lambda}}&0\\0&\wt{H}_{\lambda}\end{pmatrix}\Bigr\}.
\end{align*}
If $y<CN^{-1/2}$, then
\begin{align*}
	\tr(\hat{A}\otimes1_{N-2})\begin{pmatrix}\wt{H}_{\bar{\lambda}}&0\\0&\wt{H}_{\lambda}\end{pmatrix}(\hat{A}\otimes1_{N-2})\begin{pmatrix}\wt{H}_{\bar{\lambda}}&0\\0&\wt{H}_{\lambda}\end{pmatrix}&=\Bigl[1+O\Bigl(\frac{\log N}{\sqrt{Nt^{C}}}\Bigr)\Bigr]N\Tr{H_{\lambda}^{2}}\tr\hat{A}^{2}\\
	&=\Bigl[1+O\Bigl(\frac{\log N}{\sqrt{Nt^{C}}}\Bigr)\Bigr]N\Tr{H_{\lambda}^{2}}\tr A^{2}.
\end{align*}
Thus we can restrict to the region
\begin{align}
	\Bigl\{A\in\textup{Sym}_{2}(\mbb{R}):\|A\|&\leq\frac{\log N}{\sqrt{N\Tr{H^{2}_{\lambda}}}}\Bigr\}.
\end{align}

If $y>c>0$ and $(a,r)\in\Omega'$, then 
\begin{align*}
	S&=1+O\Bigl(\frac{\log N}{\sqrt{Nt^{C}}}\Bigr),\\
	D&=\Bigl[1+O\Bigl(\frac{\log N}{\sqrt{Nt^{C}}}\Bigr)\Bigr]a,\\
	R&=\frac{1}{\sqrt{2}}\begin{pmatrix}1&1\\i&-i\end{pmatrix}+O\Bigl(\frac{\log N}{\sqrt{Nt^{C}}}\Bigr),
\end{align*}
and hence
\begin{align*}
	&\tr(\hat{A}\otimes1_{N-2})\begin{pmatrix}\wt{H}_{\bar{\lambda}}&0\\0&\wt{H}_{\lambda}\end{pmatrix}(\hat{A}\otimes1_{N-2})\begin{pmatrix}\wt{H}_{\bar{\lambda}}&0\\0&\wt{H}_{\lambda}\end{pmatrix}\\
	&=\Bigl[1+O\Bigl(\frac{\log N}{\sqrt{Nt^{C}}}\Bigr)\Bigr]\Bigl(\frac{N\Tr{H_{\lambda}^{2}}(A_{11}+A_{22})^{2}}{4}+\frac{N\Tr{H_{\lambda}H_{\bar{\lambda}}}|A_{11}-A_{22}+2iA_{12}|^{2}}{2}\Bigr).
\end{align*}
In this case we can restrict to the region
\begin{align}
	\Bigl\{A\in\textup{Sym}_{2}(\mbb{R}):|A_{11}+A_{22}|\leq\frac{\log N}{\sqrt{N\Tr{H^{2}_{\lambda}}}},\,|A_{11}-A_{22}+2iA_{12}|\leq\frac{\log N}{\sqrt{N\Tr{H_{\lambda}H_{\bar{\lambda}}}}}\Bigr\}.
\end{align}

In either case, we can make a Taylor expansion of the determinant up to second order:
\begin{align*}
	&\det^{-1/2}\Bigl(1+i\sqrt{\wt{\mc{H}}^{(U)}(\Lambda_{T^{*}})}(\hat{A}\otimes1_{N-2})\sqrt{\wt{\mc{H}}^{(U)}(\Lambda_{T^{*}})}\Bigr)\nonumber\\
	&=\exp\Bigl\{-\frac{i}{2}\tr(\hat{A}\otimes1_{N-2})\wt{\mc{H}}^{(U)}(\Lambda_{T^{*}})+\frac{1}{4}\tr\Bigl(\bigl((\hat{A}\otimes1_{N-2})\wt{\mc{H}}^{(U)}(\Lambda_{T^{*}})\Bigr)^{\!2}\Bigr)+O\Bigl(\frac{\log^{3}N}{\sqrt{Nt^{C}}}\Bigr)\Bigr\}.
\end{align*}
For the terms in the exponential prefactor, we have
\begin{align*}
	\tr\Bigl(\frac{P}{1+P}A\Bigr)&=\tr\bigl(1-(S^{*})^{-1}D^{-1}S^{-1}\bigr)\hat{A}\\
	&=\tr\hat{A}+O\Bigl(\frac{1}{N^{3/2}t^{C}}\Bigr),
\end{align*}
and
\begin{align*}
	\wt{q}(P,U,V)&=O\Bigl(\frac{\hat{A}}{t^{C}a}\Bigr)=O\Bigl(\frac{1}{N^{3/2}t^{C}}\Bigr).
\end{align*}
Altogether we have
\begin{align}
	g(\lambda,\delta,P,U)&=\int_{\textup{Sym}_{2}(\mbb{R})}\exp\Bigl\{-\frac{2iNy}{\sqrt{1-|r|^{2}}}\Im\Bigl(\Tr{\wt{H}_{\bar{\lambda}}X_{\bar{\lambda}}\wt{H}_{\lambda}}\bar{r}\hat{A}_{12}\Bigr)\nonumber\\
	&+\frac{N}{4}\bigl(\Tr{H^{2}_{\lambda}}(\hat{A}_{11}^{2}+\hat{A}_{22}^{2})+2\Tr{H_{\bar{\lambda}}H_{\lambda}}|\hat{A}_{12}|^{2}\bigr)+O\Bigl(\frac{1}{\sqrt{Nt^{C}}}\Bigr)\Bigr\}\diff A.
\end{align}
We can shift $A$ by
\begin{align*}
	A&\mapsto A+(1+P)^{1/2}LD^{-1/2}S^{-1}\begin{pmatrix}0&-i\alpha\\i\bar{\alpha}&0\end{pmatrix}(S^{*})^{-1}D^{-1/2}L^{*}(1+P)^{1/2}
\end{align*}
for an appropriately chosen $\alpha$ to make the exponent purely quadratic. Performing the resulting integral we obtain
\begin{align}
	g(\lambda,\delta,P,U,V)&=\Bigl[1+O\Bigl(\frac{1}{\sqrt{Nt^{C}}}\Bigr)\Bigr]\frac{2(2\pi)^{3/2}}{N^{3/2}\sqrt{\Tr{H_{\lambda}^{2}}}\Tr{H_{\lambda}H_{\bar{\lambda}}}}\exp\Bigl\{-\frac{2Ny^{2}|r|^{2}\bigl|\Tr{\wt{H}_{\bar{\lambda}}X_{\bar{\lambda}}\wt{H}_{\lambda}}\bigr|^{2}}{(1-|r|^{2})\Tr{H_{\bar{\lambda}}H_{\lambda}}}\Bigr\}.
\end{align}
Combining this with
\begin{align}
	\det^{-1/2}\Bigl(1+\frac{4\eta^{2}_{\lambda}y^{2}|r|^{2}}{1-|r|^{2}}H^{(U)}_{\bar{\lambda}}\wt{H}^{(U)}_{\lambda}\Bigr)&=\Bigl[1+O\Bigl(\frac{1}{\sqrt{Nt^{C}}}\Bigr)\Bigr]\exp\Bigl\{-\frac{2\eta^{2}_{\lambda}\Tr{H^{(U)}_{\bar{\lambda}}\wt{H}^{(U)}_{\lambda}}y^{2}|r|^{2}}{1-|r|^{2}}\Bigr\},
\end{align}
and Lemma \ref{lem:qapprox}, we obtain \eqref{eq:Kapprox}.
\end{proof}

Similarly, we can prove Lemma \ref{lem:nuconc} concerning concentration of quadratic forms.
\begin{proof}[Proof of Lemma \ref{lem:nuconc}]
The proof is similar to \cite[Lemmas 8.7 and 8.10]{osman_bulk_2025} and proceeds by bounding the moment generating function. First we write
\begin{align*}
	\mbf{\hat{v}}_{i}^{T}M\mbf{\hat{v}}_{j}&=\textup{vec}(\hat{V})^{T}(E_{ij}\otimes M)\textup{vec}(\hat{V}),
\end{align*}
where $E_{ij}=\mbf{e}_{i}\mbf{e}_{j}^{T}\in\mbb{R}^{2\times2}$. Let
\begin{align*}
	\mc{M}(E)&=TR^{*}P^{-1/2}EP^{-1/2}RT^{*}\otimes M.
\end{align*}
We consider
\begin{align*}
	m(s,M)&:=\mbb{E}_{\nu}\Bigl[\exp\Bigl\{s\mbf{\hat{v}}_{i}^{T}M\mbf{\hat{v}}_{j}-st\Tr{\wt{\mc{H}}^{(U)}(\Lambda_{T^{*}})\mc{M}(E_{ij})}\Bigr\}\Bigr].
\end{align*}
Define
\begin{align*}
	\mc{Y}&=\Bigl(|\mc{X}^{(U)}(\Lambda_{T^{*}})|^{2}+\eta_{\lambda}^{2}-\frac{st}{2N}\mc{M}(P)\Bigr)^{-1}.
\end{align*}
Using the duality formula in \cite[Lemma 3.4]{osman_bulk_2025}, we obtain an integral formula similar to that in Lemma \ref{lem:Kformula}, with $g(A,P,U)$ replaced by
\begin{align*}
	\wt{g}(A,P,U)&=\det^{-1/2}\Bigl(1-\sqrt{\wt{H}^{(U)}(\Lambda_{T^{*}})}\mc{M}(P)\sqrt{\wt{H}^{(U)}(\Lambda_{T^{*}})}\Bigr)\\
	&\times\det^{-1/2}\Bigl(1+(i\hat{A}\otimes 1_{N-2})\mc{Y}\Bigr).
\end{align*}
If 
\begin{align*}
	\frac{st}{2N}\bigl\|\wt{\mc{H}}^{(U)}(\Lambda_{T^{*}})\mc{M}(P)\bigr\|<\frac{1}{2},
\end{align*}
we can treat $\mc{Y}$ as a perturbation of $\wt{\mc{H}}^{(U)}(\Lambda_{T^{*}})$ and restrict $A$ to $\|A\|<\sqrt{\frac{t^{c}}{N}}\log N$ exactly as in the proof of Lemma \ref{lem:Kapprox}. In this way we obtain the bound
\begin{align}
	m(s,M)&\leq C\Bigl|\det^{-1/2}\Bigl(1-\sqrt{\wt{H}^{(U)}(\Lambda_{T^{*}})}\mc{M}(P)\sqrt{\wt{H}^{(U)}(\Lambda_{T^{*}})}\Bigr)\Bigr|\nonumber\\
	&\leq C\exp\Bigl\{\frac{Cs^{2}t^{2}}{N}\Tr{\wt{H}^{(U)}(\Lambda_{T^{*}})\mc{M}(P)\wt{H}^{(U)}(\Lambda_{T^{*}})\mc{M}(P)}\Bigr\}.
\end{align}
By Markov's inequality, we obtain
\begin{align}
	\mbf{\hat{v}}_{i}^{T}M\mbf{\hat{v}}_{j}&=t\Tr{\wt{\mc{H}}^{(U)}(\Lambda_{T^{*}})\mc{M}(E_{ij})}+O_{\prec}\Bigl(\frac{1}{\sqrt{Nt^{C}}}\Bigr).
\end{align}
We use Lemma \ref{lem:mcH} to write
\begin{align*}
	\wt{\mc{H}}^{(U)}(\Lambda_{T^{*}})&=E_{11}\otimes\wt{H}^{(U)}_{\bar{\lambda}}+E_{22}\otimes\wt{H}^{(U)}_{\lambda}.
\end{align*}
If $y>c>0$ and $(a,r)\in\Omega'$, then as in the proof of Lemma \ref{lem:Kapprox} we have
\begin{align*}
	\mc{M}(E)&=\Bigl[1+O(\frac{\log N}{\sqrt{Nt^{C}}}\Bigr)\Bigr]E\otimes M
\end{align*}
and hence
\begin{align*}
	\Tr{\wt{\mc{H}}^{(U)}(\Lambda_{T^{*}})\mc{M}(E)}&=\tr(EE_{11})\Tr{\wt{H}^{(U)}_{\bar{\lambda}}M}+\tr(EE_{22})\Tr{\wt{H}^{(U)}_{\lambda}M}.
\end{align*}
If $y<CN^{-1/2}$ and $(a,r)\in\Omega'$, then we have
\begin{align*}
	\wt{\mc{H}}^{(U)}(\Lambda_{T^{*}})&=\Bigl[1+O\Bigl(\frac{\log N}{\sqrt{Nt^{C}}}\Bigr)\Bigr]1_{2}\otimes\wt{H}^{(U)}_{x}
\end{align*}
and hence
\begin{align*}
	\Tr{\wt{\mc{H}}^{(U)}(\Lambda_{T^{*}})\mc{M}(E)}&=\tr(TR^{*}P^{-1/2}EP^{-1/2}RT^{*})\Tr{\wt{H}^{(U)}_{x}M}+O\Bigl(\frac{1}{\sqrt{Nt^{C}}}\Bigr)\\
	&=\tr(E)\Tr{\wt{H}^{(U)}_{x}M}+O\Bigl(\frac{1}{\sqrt{Nt^{C}}}\Bigr).
\end{align*}
In both cases, we obtain \eqref{eq:nuconc1} and \eqref{eq:nuconc2}.
\end{proof}

\section{Proof of Theorems \ref{thm1} and \ref{thm2}}\label{sec:thmproof}
Theorems \ref{thm1} and \ref{thm2} can be deduced from the universality for Gaussian-divisible matrices following the arguments in \cite{osman_universality_2026}, which we now sketch. The comparison is carried out using Girko's formula and the following approximate overlap:
\begin{align}
	\wt{\mc{O}}(z)&:=\Bigl(\frac{1}{\pi}\int_{0}^{N^{\xi}\eta}\tr \Im(G_{\lambda}(E+i\eta))F\Im(G_{\lambda}(E+i\eta))F^{*}\diff E\Bigr)^{\!-1},
\end{align}
where $\eta=N^{-1-\epsilon},\,0<\xi<\epsilon$ and
\begin{align}
	F&=\begin{pmatrix}0&1\\0&0\end{pmatrix}.
\end{align}
By \cite[Lemma 6.4]{osman_universality_2026}, we have
\begin{align}
	(\wt{\mc{O}}(\lambda_{n}))^{-1}&=\bigl[1+O(N^{-\xi})\bigr](\mc{O}_{n,n})^{-1},
\end{align}
with probability at least $1-N^{-\epsilon}$. This leads to the approximation
\begin{align}
	\mbb{E}\sum_{n}f\bigl(N^{1/2}(\lambda_{n}-z),N(\mc{O}_{n,n})^{-1}\bigr)&=\mbb{E}\sum_{n}f\bigl(N^{1/2}(\lambda_{n}-z),N(\wt{\mc{O}}(\lambda_{n}))^{-1}\bigr)+O(N^{-\xi}).\label{eq:u1}
\end{align}
Since $\wt{\mc{O}}(z)\in C^{2}(\mbb{C})$, we can apply Girko's formula
\begin{align}
	\sum_{n}f\bigl(\lambda_{n},\wt{\mc{O}}(\lambda_{n})\bigr)&=\frac{1}{2\pi}\int_{\mbb{C}}\Delta_{\lambda}\bigl(f(\lambda,\wt{\mc{O}}(\lambda)\bigr)\log|\det(X-\lambda)|\diff\lambda.
\end{align}
We now use the Lindeberg method to prove universality of the left-hand side of \eqref{eq:u1} (this step requires $f\in C^{6}$). From this we deduce that, for sufficiently small $\delta>0$,
\begin{align}
	\mbb{P}\bigl(N^{1/2}|\lambda_{n}-z|<C,\,\mc{O}_{n,n}\geq N^{1+\delta}\bigr)&\leq CN^{-2\delta},
\end{align}
which allows us to approximate
\begin{align}
	\mbb{E}\sum_{n}f\bigl(N^{1/2}(\lambda_{n}-z),N^{-1}\mc{O}_{n,n}\bigr)&=\mbb{E}\sum_{n}f\bigl(N^{1/2}(\lambda_{n}-z),N^{-1}\wt{\mc{O}}(\lambda_{n})\bigr)+O(N^{-\delta}).\label{eq:u2}
\end{align}
We now repeat the argument to deduce universality of the left-hand side of \eqref{eq:u2}. Finally, we choose $f$ such that $\textup{dist}(\textup{supp}(f),\mbb{R})\geq N^{-\epsilon}$ in order to approximate the sum over complex eigenvalues with a sum over all eigenvalues:
\begin{align}
	\mbb{E}\sum_{n=1}^{N_{\mbb{C}}}f\bigl(N^{1/2}(\lambda_{n}-z),N^{-1}\mc{O}_{n,n}\bigr)&=\mbb{E}\sum_{n}f\bigl(N^{1/2}(\lambda_{n}-z),N^{-1}\mc{O}_{n,n}\bigr)+O(N^{-\epsilon}).
\end{align}
This approximation follows from the universality of correlation functions in \cite{osman_bulk_2025}.

\appendix
\section{Deferred Proofs}
\begin{proof}[Proof of Lemma \ref{lem:Fformula}]
Representing the determinants by integrals over vectors $\psi_{j}$ of anti-commuting variables we have
\begin{align*}
    F(\lambda,\delta,V)&=e^{-\frac{N}{2}\tr Z^{T}ZV^{T}V+\sum_{j=1}^{2}(\lambda\psi_{j}^{*}\psi_{j}+\bar{\lambda}\psi_{j+2}^{*}\psi_{j+2})}\\
    &\times\int \int_{\mbb{M}_{N-2}}e^{-\frac{N}{2}\tr(1+VV^{T})XX^{T}+\tr\left(NVZ^{T}V^{T}+\sum_{j=1}^{4}\psi_{j}\psi_{j}^{*}\right)X}\diff X \diff\psi\\
    &=\det^{-(N-2)/2}\left(1+VV^{T}\right)e^{-\frac{N}{2}\tr Z^{T}ZV^{T}V+\sum_{j=1}^{2}(\lambda\psi_{j}^{*}\psi_{j}+\bar{\lambda}\psi_{j+2}^{*}\psi_{j+2})}\\
    &\times\exp\left\{\frac{1}{2N}\tr\left(NVZ^{T}V^{T}+\sum_{j=1}^{4}\psi_{j}\psi_{j}^{*}\right)(1+VV^{T})^{-1}\left(NVZV^{T}-\sum_{j=1}^{4}\bar{\psi}_{j}\psi_{j}^{T}\right)\right\}.
\end{align*}
For the quartic term we introduce an auxilliary integration over $\textup{Skew}_{4}(\mbb{C})$:
\begin{align*}
    &\exp\left\{\frac{1}{2N}\sum_{j,k=1}^{4}(\psi_{j}^{*}(1+VV^{T})^{-1}\bar{\psi}_{k})(\psi_{k}^{T}\psi_{j})\right\}\\
    &=\left(\frac{N}{\pi}\right)^{6}\int_{\textup{Skew}_{4}(\mbb{C})}e^{-\frac{N}{2}\tr|Q|^{2}-\frac{1}{2}\sum_{j,k=1}^{4}\bigl(Q_{kj}\psi_{k}^{T}\psi_{j}+\bar{Q}_{kj}\psi_{j}^{*}(1+VV^{T})^{-1}\bar{\psi}_{k}\bigr)}\diff Q.
\end{align*}
The exponent is now the following quadratic form in the anticommuting variables:
\begin{align*}
    &\sum_{j=1}^{2}(\lambda\psi_{j}^{*}\psi_{j}+\bar{\lambda}\psi_{j+2}^{*}\psi_{j+2})-\sum_{j=1}^{4}\psi_{j}^{*}(1+VV^{T})^{-1}VZV^{T}\psi_{j}\\
    &-\frac{1}{2}\sum_{j,k=1}^{4}\bigl(Q_{kj}\psi_{k}^{T}\psi_{j}+\bar{Q}_{kj}\psi_{j}^{*}(1+VV^{T})^{-1}\bar{\psi}_{k}\bigr).
\end{align*}
Introducing the vector $\psi=(\psi_{1}^{T},\,...,\psi_{4}^{T},\psi_{1}^{*},...,\psi_{4}^{*})^{T}$, we can write this as $\frac{1}{2}\psi^{T}M(Q)\psi$, where
\begin{align*}
    M(Q)&:=\begin{pmatrix}Q\otimes1_{N-2}&-1_{4}\otimes VZ^{T}V^{T}(1+VV^{T})^{-1}+\Lambda_{4}\otimes1_{N-2}\\1_{4}\otimes(1+VV^{T})^{-1}VZV^{T}-\Lambda_{4}\otimes1_{N-2}&Q^{*}\otimes(1+VV^{T})^{-1}\end{pmatrix},
\end{align*}
and $\Lambda_{4}=\diag(z,\,z,\,\bar{z},\,\bar{z})$. The integral over $\psi$ gives the pfaffian of $M(Q)$:
\begin{align*}
    F(\lambda,\delta,V)&=\det^{-(N-2)/2}(1+VV^{T})e^{-\frac{N}{2}\tr (1+V^{T}V)^{-1}ZV^{T}VZ^{T}}\\
    &\times\left(\frac{N}{\pi}\right)^{6}\int_{\textup{Skew}_{4}(\mbb{C})}e^{-\frac{N}{2}\tr |Q|^{2}}\pf M(Q)\diff Q.
\end{align*}
Observe that this depends on $V$ only through the combination $V^{T}V$. Indeed, there is an orthogonal $U\in O(N-2)$ such that
\begin{align*}
    U^{T}V&=\begin{pmatrix}0\\\sqrt{V^{T}V}\end{pmatrix},
\end{align*}
from which we deduce that
\begin{align*}
    \pf M(Q)&=\pf^{N-4}\begin{pmatrix}Q&\Lambda_{4}\\-\Lambda_{4}&Q^{*}\end{pmatrix}\tilde{h}(Q,V^{T}V),
\end{align*}
where $\tilde{h}(Q,P)$ is given by
\begin{align}
	\tilde{h}(Q,P)&=\pf\begin{pmatrix}Q\otimes1_{2}&-1_{4}\otimes P^{1/2}Z^{T}P^{1/2}(1+P)^{-1}+\Lambda_{4}\otimes1_{2}\\1_{4}\otimes (1+P)^{-1}P^{1/2}ZP^{1/2}-\Lambda_{4}\otimes1_{2}&Q^{*}\otimes(1+P)^{-1}\end{pmatrix}.
\end{align}
Extracting a factor of 
\begin{align}
	\begin{pmatrix}1_{4}\otimes P^{1/2}&0\\0&1_{4}\otimes P^{1/2}(1+P)^{-1}\end{pmatrix}
\end{align}
on the left and right of the matrix inside the Pfaffian, we obtain
\begin{align}
	\tilde{h}(Q,P)&=\det^{4}\Bigl(\frac{P}{1+P}\Bigr)h(Q,P),
\end{align}
and hence obtain \eqref{eq:expectation}
\end{proof}

\begin{proof}[Proof of Lemma \ref{lem:det}]
Let $M=\bigl|\mc{X}\bigl(Z_{\sqrt{1+P}}\bigr)\bigr|^{2}$, so that
\begin{align*}
	M&=1_{2}\otimes XX^{T}-(1+P)^{-1/2}Z(1+P)^{1/2}\otimes X-(1+P)^{1/2}Z^{T}(1+P)^{-1/2}\otimes X^{T}\\
	&+(1+P)^{1/2}Z^{T}(1+P)^{-1}Z^{T}P^{1/2}\otimes1_{N}.
\end{align*}
Extracting a factor of $(1+P)^{1/2}\otimes1_{N}$ on the left and $P^{-1/2}\otimes1_{N}$ on the right, we have
\begin{align*}
	&((1+P)^{-1/2}\otimes1_{N})M((1+P)^{1/2}\otimes1_{N})\nonumber\\
	&=1_{2}\otimes XX^{T}-(1+P)^{-1}Z(1+P)\otimes X-\lambda^{T}\otimes X^{T}+Z^{T}(1+P)^{-1}Z(1+P)\otimes1_{N}.
\end{align*}
Writing $Z=R\Lambda L^{*}$ and extracting factors of $R$ and $L$, we have
\begin{align*}
	&(R^{*}(1+P)^{-1/2}\otimes1_{N})M((1+P)^{1/2}L\otimes1_{N})\nonumber\\
	&=1_{2}\otimes XX^{T}-(P')^{-1}\Lambda P'\otimes X-\Lambda^{*}\otimes X^{T}+\Lambda^{*}(P')^{-1}\Lambda P'\otimes1_{N}.
\end{align*}
Finally, writing $P'=D^{1/2}S^{*}SD^{1/2}$ and extracting factors of $D$ and $S$, we have
\begin{align*}
	&(SD^{1/2}R^{*}(1+P)^{-1/2}\otimes1_{N})M((1+P)^{1/2}LD^{-1/2}S^{-1}\otimes1_{N})\nonumber\\
	&=1_{2}\otimes XX^{T}-(S^{*})^{-1}\Lambda S^{*}\otimes X-S\Lambda^{*}S^{-1}\otimes X^{T}+S\Lambda^{*}S^{-1}(S^{*})^{-1}\Lambda S^{*}\otimes1_{N}\\
	&=\bigl|\mc{X}\bigl(\Lambda_{T^{*}}\bigr)\bigr|^{2}.
\end{align*}

To prove \eqref{eq:det2}, we observe that, with $s=\frac{r}{\sqrt{1-|r|^{2}}}$ we have
\begin{align*}
	\det(|\mc{X}(Z_{\sqrt{1+P}})|^{2}+\eta^{2})&=\det\begin{pmatrix}|X-\lambda|^{2}+\eta^{2}+4y^{2}|s|^{2}&-2iy\bar{s}(X^{T}-\lambda)\\2iys(X-\bar{\lambda})&|X-\bar{\lambda}|^{2}+\eta^{2}\end{pmatrix}\\
	&=\det\bigl(|X-\lambda|^{2}+4y^{2}|s|^{2}(1-(X^{T}-\lambda)(|X-\bar{\lambda}|^{2}+\eta^{2})^{-1}(X-\bar{\lambda}))\bigr)\nonumber\\
	&\times\det(|X-\bar{\lambda}|^{2}+\eta^{2}).
\end{align*}
Using $1-A^{*}(AA^{*}+\eta^{2})^{-1}A=\eta^{2}(A^{*}A+\eta^{2})^{-1}$, we obtain \eqref{eq:det2}.
\end{proof}

\end{document}